\documentclass[10pt]{amsart}
\usepackage{latexsym}
\usepackage{amsmath}
\usepackage{amssymb}
\usepackage{mathrsfs}
\usepackage{graphicx}
\usepackage{color}
\usepackage{pgfpages}
\usepackage{ifthen}
\usepackage{leftidx,tensor}
\usepackage[T1]{fontenc}
\usepackage[latin1]{inputenc}
\usepackage{mathtools}
\usepackage{comment}
\usepackage{dsfont}
\usepackage[nocompress]{cite}

\usepackage{xcolor}
\definecolor{darkgreen}{RGB}{0,100,0}

\usepackage[shortlabels]{enumitem}
\usepackage{aliascnt}
\usepackage[bookmarks=true,pdfstartview=FitH, pdfborder={0 0 0}, colorlinks=true,citecolor=red, linkcolor=blue]{hyperref}
\usepackage{bbm}
\usepackage{nicefrac}

\theoremstyle{plain}
\newtheorem{thm}{Theorem}[section]
\newaliascnt{cor}{thm}
\newaliascnt{prop}{thm}
\newaliascnt{lem}{thm}
\newtheorem{cor}[cor]{Corollary}
\newtheorem{prop}[prop]{Proposition}
\newtheorem{lem}[lem]{Lemma}
\aliascntresetthe{cor}
\aliascntresetthe{prop}
\aliascntresetthe{lem} 
\theoremstyle{definition}
\newaliascnt{defn}{thm}
\newaliascnt{asu}{thm}
\newaliascnt{con}{thm}

\newtheorem{asu}[asu]{Assumption}

\aliascntresetthe{defn}
\aliascntresetthe{asu}
\aliascntresetthe{con}
\newcounter{stp}
\newcounter{stpi}
\newcounter{stpci}
\newcounter{stpiii}

\theoremstyle{remark}
\newaliascnt{rem}{thm}
\newaliascnt{exa}{thm}
\newaliascnt{masu}{thm}
\newaliascnt{nota}{thm}
\newaliascnt{sett}{thm}
\newtheorem{rem}[rem]{Remark}

\aliascntresetthe{rem}
\aliascntresetthe{exa}
\aliascntresetthe{masu}
\aliascntresetthe{nota}
\aliascntresetthe{sett}
\numberwithin{equation}{section}

\setlist[enumerate]{font = \normalfont}

\newcommand {\N}	{\mathrm{N}}

\newcommand {\R}	{\mathbb{R}}

\newcommand {\E}	{\mathbb{E}}

\newcommand {\T}	{\mathbb{T}}

\renewcommand{\d}{\, \mathrm{d}}

\newcommand{\D}{\mathrm{D}}

\renewcommand{\H}{\mathrm{H}}

	\newcommand{\dk}[1]{\partial_{#1}}
	\newcommand{\dt}{\dk{t}}

	\newcommand{\eps}{\varepsilon}
	\renewcommand{\phi}{\varphi}
	
	\renewcommand{\bar}[1]{\overline{#1}}
	\newcommand{\vbar}{\bar{v}}
	
	\newcommand{\vtilde}{\tilde{v}}

	\renewcommand{\div}{\mathrm{div} \, }

	\newcommand{\rC}{\mathrm{C}}
	\newcommand{\rL}{\mathrm{L}}
	\newcommand{\rW}{\mathrm{W}}
	\newcommand{\rH}{\H}
   
	\newcommand{\rB}{\mathrm{B}}

	\newcommand{\rLq}{\rL^q}
	\newcommand{\rLp}{\rL^p}

	\newcommand{\rX}{\mathrm X}

\newcommand{\cA}{\mathcal{A}}
\title[Compressible primitive equations]{Global strong well-posedness for large data of the 2D compressible primitive equations}

\author{Matthias Hieber}
\address{Technische Universit\"{a}t Darmstadt,
Schlo\ss{}gartenstra{\ss}e 7, 64289 Darmstadt, Germany.}
\email{hieber@mathematik.tu-darmstadt.de}

\author{Quansen Jiu}
\address{School of Mathematical Sciences, Capital Normal University, Beijing
100048, P. R. China}
\email{ jiuqs@mail.cnu.edu.cn }

\author{Lin Ma}
\address{State Key Laboratory of Mathematical Sciences, Academy of Mathematics and Systems Science,
Chinese Academy of Sciences, Beijing 100190, China}
\email{malin.cnu@foxmail.com}

\author{Tarek Z\"{o}chling}
\address{Technische Universit\"{a}t Darmstadt,
Schlo\ss{}gartenstra{\ss}e 7, 64289 Darmstadt, Germany.}
\email{zoechling@mathematik.tu-darmstadt.de}

\begin{document}

\keywords{Compressible primitive equations, global existence and uniqueness of strong solutions for large data, hydrostatic Lagrange transformation. \\
Matthias Hieber and Tarek Z\"ochling gratefully acknowledge the support by the Deutsche Forschungsgemeinschaft (DFG) through the Research Unit FOR~5528. Lin Ma would like to thank
the Department of Mathematics at TU Darmstadt for its warm hospitality during her stay at TU Darmstadt and during  which parts of the content of this article were developed. }

\begin{abstract}
This article establishes the global existence and uniqueness of strong solutions for large initial data $(\xi_0,v_0) \in \rH^1 \times \H^1$ to the two-dimensional compressible primitive equations.
\end{abstract}

\maketitle
\section{Introduction}
\label{sec:intro}
\noindent
The primitive equations are widely considered as a core model for representing geophysical flows. They are derived from the Navier-Stokes or
Boussinesq equations under the assumption of the hydrostatic balance of the pressure term.  The three-dimensional version of the primitive equations was introduced in a series of articles
by Lions, Temam, and Wang ~\cite{LTW:92a, LTW:92b, LTW:95} and has since been the subject of extensive mathematical investigations.

For the case of the {\em incompressible} primitive equations, the authors aforementioned established the existence of global weak solutions. Their uniqueness remains an open question until today.
Cao and Titi \cite{CT:07} proved in their celebrated work the global existence and uniqueness of strong solutions to the incompressible primitive equations for large initial data related to  $\rH^1$.



The analysis of the {\em compressible} primitive equations is significantly less understood and it has been a challenging problem for many years to decide whether these equations are
globally well-posed in the weak or the  strong sense, respectively.

In this article, we consider the two-dimensional compressible primitive equations and establish the global existence and uniqueness of strong solutions for large initial data $ (\xi_0,v_0)$ belonging to
$\rH^{1,q} \times \rB_{qp}^{2(1-\nicefrac{1}{p})}$ for $p,q\in[2,\infty)$ such that $1/p+1/(2q)\notin\{1,1/2\}$. Let us emphasize  that our result
includes in particular the case of $p = q = 2$, meaning that we obtain global strong well-posedness in this case for data belonging to   $\rH^{1} \times \rH^1$. 

Let us compare this result with the situation of the compressible Navier-Stokes equations. Concerning weak solutions, we refer here to the works of Lions \cite{PLL98} and Feireisl \cite{F:04} and to
work of Matsumura and Nishida \cite{MN:83} for strong solutions. In the specific case of two spatial dimensions, we highlight the contribution of Hoff \cite{Hof:02} and more recently
the one by Danchin and Mucha \cite{DM:23}. The latter establishes strong, global well-posedness of the two-dimensional Navier-Stokes equations provided one of the two Lam\'e parameters is large and provided
the pressure satisfies the relation $p=c\varrho$ for some constant $c$. {For the one-dimensional Navier-Stokes equations global existence for large data is well known and we refer to \cite{B:85, KS:77, SH:98} for more details. 
Our result thus presents an affirmative answer} to the global, strong  well-posedness problem for the two-dimensional compressible primitive equations, whereas the corresponding general result for compressible Navier--Stokes equations is known in one spatial dimension.

For the existence of weak solutions in the two dimensional compressible situation we refer to the work of Gatapov and
Kazhikhov \cite{GK:05}. Local and global strong well-posedness for the compressible primitive equations with small initial data were investigated  in various settings by Liu, Titi in
\cite{LT:23, LT:20, LT:21} and recently by Hieber, Iida, Roy and Z\"ochling in \cite{HIRZ:25}.


Before describing the idea of our approach, let us comment first further on related results.  The existence and uniqueness of weak solutions in the two-dimensional incompressible situation was
investigated before by Bresch, Guill\'en-Gonz\'alez, Kazhikhov, Lemoine, Masmoudi, {Rodr\'iguez-Bellido} in
\cite{BGMR:03, BKL:04} and more recently by Binz and Iida in \cite{BI:25} and Ju in \cite{J:17}. Note that only partial answers  to the uniqueness problem were given in all the articles.  
With regard to strong solutions, we have already referred to Cao and Titi \cite{CT:07} for their work on the global existence and uniqueness of solutions to the incompressible primitive equations
for large initial data belonging to  $\rH^1$. In \cite{HK:16,GGHHK:20,GGHHK:20b}, their result was extended to the case of initial data belonging to critical spaces $\rB^{2/q}_{qp}$ or to
continuous initial data subject to small $\rL^\infty$-perturbations.

Concerning the compressible case in the two dimensional setting we already mentioned the work by Gatapov and Kazhikhov \cite{GK:05}, who claimed  to prove the  global existence of weak solutions.
Their approach is based on  Schauder's fixed-point theorem and additional regularity properties of weak
solutions yielding then the compactness of the underlying fixed point mapping. 
Similar approaches have been established  in \cite{EN:12}.

Let us also note that the existence of weak solutions in  the case of degenerate viscosities was studied in \cite{LT:weak, DJW:20}.
The uniqueness of weak solutions having  strong regularity properties has been addressed for the two-dimensional compressible primitive equations in \cite{JMW:18}.
For the case of density-dependent viscosities the local existence and uniqueness of strong solutions  was proven in \cite{W:21}. 

Our approach proceeds in two main steps: First, we adapt the hydrostatic Lagrangian transformation introduced in \cite{HIRZ:25} to the two-dimensional setting. This transformation enables us
to reformulate the compressible primitive equations as an  evolution equation. Within this framework, we establish first the local-in-time existence of strong solutions as well as a blow-up
criterion for the solution. 
Secondly, we return to the Eulerian formulation and derive global a-priori estimates for the system. More specifically, we obtain bounds for the density in the
space $\rL^\infty_t \rH^1_x \cap \rH^1_t \rL^2_x$, and for the velocity in $\rL^2_t \rH^2_x \cap \rH^1_t \rL^2_x$. A key step in the derivation of these a-priori estimates is the decomposition
of the velocity field into barotropic and baroclinic modes, see also \cite{CT:07, HK:16, GK:05}. More precisely, we decompose  the velocity $v$ as $v = \vbar + \vtilde$  where
$\vbar=\int_0^1v(\cdot,y)\,\d y$
.

This leads us to a system of two coupled equations: one for the vertical average $\vbar$, and one for the fluctuation $\vtilde$. The equation for $\vbar$ then resembles a one-dimensional
compressible Navier-Stokes equation.
Concerning the one-dimensional compressible Navier-Stokes equations, we refer to \cite{B:85, KS:77, SH:98}. Let us  remark that, in contrast to the incompressible case,
where the above splitting is commonly used, see \cite{CT:07, HK:16}, the equation for $\vtilde$  presents in the compressible setting additional challenges. In fact, the baroclinic equation contains the additional coupling term $\partial_x(\xi\int_0^1\vtilde^2\,\d y)$, and there is a two-derivative gap in the regularity between the vertical and horizontal velocity components. Combining our regularity properties of both components and making use
of Ladyzhenskaya's estimate, we obtain
the desired bounds for the full velocity field $v$. These new  a-priori bounds obtained are of crucial importance for our analysis. Combining them with the blow-up criterion developed earlier yields
the global well-posedness of strong solutions of the compressible primitive equations in two dimensions.

The article is structured as follows: In \autoref{sec: prelim main}, we introduce the two-dimensional compressible primitive equations, along with the relevant notation and function spaces. The main result is stated in \autoref{sec:main}. To establish local well-posedness, we first present the hydrostatic Lagrangian transform in \autoref{sec: lagrange}, followed by the analysis of the linearized system and the local existence result in \autoref{sec:local}. Finally, in \autoref{sec: a priori}, we derive the global a-priori estimates, which lead to the desired global well-posedness.

\section{Preliminaries}\label{sec: prelim main}
\noindent
We consider the two-dimensional compressible primitive equations in a cylindrical domain $\Omega = \T \times (0,1)$. By $\T$ we denote the unit interval $(0,1)$ with periodic boundary conditions.
The system is given by
\begin{equation}
	\left\{
	\begin{aligned}
        \dt \varrho +\div  (\varrho u)  &=0, &&\text{ on }\Omega \times (0,T), \\
		\varrho \left (\dt  v +u \cdot \nabla v \right )  - (\mu +\mu') \partial_{xx}v- \mu \partial_{yy} v +  \partial_x p &= 0, &&\text{ on } \Omega\times (0,T),  \\
		  \partial_y p &= 0  , &&\text{ on } \Omega \times (0,T), \\ 
p &=  c\varrho^\gamma, &&\text{ on } \Omega \times (0,T),  \\
v(0)&= v_0, \quad \varrho(0)=\varrho_0 \\
\end{aligned}
\right. 
\label{eq:cpeprel}\tag{2D-CPE}
\end{equation}
for some $c>0$ and $\gamma \geq 1$ and supplemented by the boundary conditions
\begin{equation}\label{eq:bc}
\begin{aligned} 
     (\partial_y v)|_{\T \times \{ 0 \} \cup \T \times \{1 \}}  = 0  \ \text{ and } \   w|_{\T \times \{ 0\} \cup \T \times \{ 1 \}} = 0. 
\end{aligned} 
\end{equation}
Here, $u = (v, w) : \Omega \rightarrow \R^2$ denotes the velocity, $p : \Omega \rightarrow \R$ the pressure and $\varrho : \Omega \rightarrow \R$ the density. The Lam\'e coefficients
$\mu$ and $\mu'$ are assumed to satisfy the standard conditions $\mu>0$ and  $\mu+ \mu'>0$.  We consider here the case of a polytropic pressure law $p= c \varrho^\gamma$. For simplicity of notation we will consider only the case
$c=1$ in the following. We deduce from
\eqref{eq:cpeprel}$_3$ as well as \eqref{eq:cpeprel}$_4$ that the density is independent of the vertical variable and
therefore it is sufficient to consider its value at the surface $\xi(t,x) \coloneqq \varrho(t,x,y=0) $. After averaging the continuity equation of
\eqref{eq:cpeprel}, taking into account the boundary conditions for $w$, the above system reads as 
\begin{equation}
	\left\{
	\begin{aligned}
        \dt \xi +\partial_x  (\xi \vbar)  &=0, &&\text{ on }\T \times (0,T), \\
		\xi \left (\dt  v +u \cdot \nabla v \right )  - \nu \partial_{xx}v- \mu \partial_{yy} v +  \partial_x (\xi^\gamma)&= 0, &&\text{ on } \Omega\times (0,T),  \\
		  \partial_y \xi &= 0 , &&\text{ on } \Omega \times (0,T). \\ 
          v(0)&= v_0, \quad \xi(0)=\xi_0, \\
	\end{aligned}
	\right. 
	\label{eq: CPE simplified}
\end{equation}
{ 
where $\nu=\mu+\mu'$ denotes the horizontal viscosity coefficient.
} 
As for the incompressible primitive equations, where the vertical velocity  is determined by the divergence free  condition, see  e.\ g. \cite{HK:16}, we find that $w$ is determined by the
horizontal velocity $v$ and the density $\xi$. More precisely, 
comparing \eqref{eq:cpeprel}$_1$ and \eqref{eq: CPE simplified}$_1$ yields
\begin{equation}
    \label{eq:w}
    \xi w = - \int_0^y \partial_x (\xi \vtilde) \d y',
\end{equation} 
where $\vtilde = v -\vbar$ and { 
$\vbar(t,x)=\int_0^1v(t,x,y)\,\d y$
}. 
{ 
The reconstruction \eqref{eq:w} satisfies both wall conditions, namely
\begin{equation*}
 (\xi w)(t,x,0)=0 \ \text{ and } \
 (\xi w)(t,x,1)=-\partial_x\left(\xi\int_0^1\vtilde\,\d y\right)=0.
\end{equation*}
Since $\xi>0$, this gives $w=0$ at $y=0,1$.
}
Observe  that there is a two-derivative gap between the horizontal velocity $v$ and the
vertical velocity $w$ since $w$ also depends on the derivative of the density.

At this point, some words about our approach for solving \eqref{eq: CPE simplified} are in order.
Let $s \in \R$ and $p,q \in (1,\infty)$. In the sequel, we denote by $\rW^{s,q}(\Omega)$ the fractional Sobolev spaces, by $\rH^{s,q}(\Omega)$ the Bessel potential spaces and  by $\rB^{s}_{qp}(\Omega)$ the Besov spaces, where $\Omega \subset \R^n$ is an open set.
As usual, we set $\rH^{0,q}(\Omega) := \rL^q(\Omega)$ and note that $\rH^{s,q}(\Omega)$ coincides with the 
classical Sobolev space $\rW^{m,q}(\Omega)$ provided  $s=m \in \N$. For more information on function spaces we refer e.\ g. to \cite{Ama:19} and \cite{Tri:78}.  
Concerning the solution and data spaces we first define the spaces
\begin{equation*}
\begin{aligned}
\rX_0 &:= \rH^{1,q}(\T) \times \rLq(\Omega) \quad \mbox{and} \\
\rX_1 &:= \rH^{1,q}(\T) \times  \mathrm{Y}, \mbox{ where }  \mathrm{Y}:=  \{ v \in \rH^{2,q} (\Omega) \colon \ \partial_y v = 0 \text{ on }\Gamma_u \cup  \Gamma_b  \},
\end{aligned}  
\end{equation*}
where $\Gamma_u = \T \times \{1\}$ and $\Gamma_b=\T \times\{0\}$.
Then given $0< T \leq \infty$, we define the data space $\E_{0,T}$ and the solution space $\E_{1,T}$ by  
\begin{equation*}
    \begin{aligned}
        \E_{0,T} \coloneqq \rLp(0,T;\rX_0) 
        \quad \text{ and } \quad  
        \E_{1,T} \coloneqq \rH^{1,p}(0,T;\rX_0) \cap \rLp(0,T;\rX_1).
    \end{aligned}
\end{equation*}
Moreover, we introduce the solution and data spaces concerning only the velocity by
\begin{equation*}
    \begin{aligned}
        \E^v_{0,T} \coloneqq \rLp(0,T;\rLq(\Omega)), \quad \E^v_{1,T } = \rH^{1,p}(0,T; \rLq(\Omega) {)} \cap \rLp(0,T; \mathrm{Y}).
    \end{aligned}
\end{equation*}

\section{Main result}\label{sec:main}
\noindent
We are now in a position to formulate our main result on the global strong well-posedness of \eqref{eq: CPE simplified} for arbitrarily large data. Specifically, we suppose that the initial data satisfy the following assumptions.

\begin{asu}\label{asu: data}
Let $p,q\in [2,\infty)$ such that $\frac{1}{p} + \frac{1}{2q} \notin \{1,1/2\}$  and assume that 
 \begin{enumerate}[(i)]
        \item $\xi_0 \in \rH^{1,q}(\T)$ satisfies $M_1 \leq \xi_0 \leq M_2$ for  some constants $M_1, M_2 >0$  and all $x \in \T$.  
        \item $v_0 \in \rB_{qp}^{2(1-\nicefrac{1}{p})}(\Omega) \ $ satisfies $\ (\partial_y v_0)|_{\T \times \{ 0 \} \cup \T \times \{1 \}}=0 \ $ if $\frac{1}{2q}+ \frac{1}{p} <  \frac{1}{2}$.
\end{enumerate}
\end{asu}
		
\begin{thm}[Global strong well-posedness of \eqref{eq:cpeprel}]\label{thm:globalwellposed} \mbox{} \\
  Let $T>0$, $p ,q\in [2,\infty)$, $\gamma \geq 1$ and assume that $(\xi_0,v_0)$ satisfies \autoref{asu: data}. Then there is a unique, strong solution $(\xi,v)$ to \eqref{eq: CPE simplified}
  subject to \eqref{eq:bc} satisfying
\begin{equation*}
		\begin{aligned}
			\xi \in \rL^\infty(0,T;\rH^{1,q}(\T)) \cap  \rH^{1,p}(0,T;\rL^q(\T)) \ \text{ and }\ v \in \rLp(0,T;\rH^{2,q}(\Omega)) \cap \rH^{1,p}(0,T;\rLq(\Omega))
	   \end{aligned}
\end{equation*}
and there are constants $M_1^\ast$, $M_2^\ast>0$ such that $M_1^\ast \leq \xi \leq M_2^\ast$ for all $(t,x) \in [0,T]\times \T$. 
\end{thm}

\begin{rem}{\rm 
    Note that the results given in \autoref{thm:globalwellposed} above are formulated  for the reformulated system \eqref{eq: CPE simplified}. In fact, the density evaluated at the
    surface $\xi$ is the relevant quantity for the density $\varrho$ and the vertical velocity $w$ can be recovered from \eqref{eq:w} as well. Hence, the well-posedness results stated
    above carry over to the original system  \eqref{eq:cpeprel}. 
}
\end{rem}

\section{Hydrostatic Lagrangian Coordinates}\label{sec: lagrange}
\noindent
In this section, we introduce the \emph{hydrostatic Lagrangian transformation} tailored to the two-dimensional compressible primitive equations. For a detailed discussion in the
three-dimensional setting, we refer to \cite{HIRZ:25}. This transformation enables us to treat the system \eqref{eq: CPE simplified}, a coupled hyperbolic-parabolic system, as a nonlinear
parabolic evolution equation. We define then a one-dimensional flow along the averaged velocity $\vbar$, that is, the solution $\rX$ of the differential equation 
\begin{equation}\label{eq: hydrostatic}\left\{
\begin{aligned}
   \dt \rX(t,x_\rH)&=\vbar(t,\rX(t,x_\rH)), \quad t \in (0,T),\\
    \rX(0,x_\rH)&=x_\rH,
\end{aligned}
\right.
\end{equation} where $x_\rH \in \mathbb{T}$.
 {We denote the Eulerian horizontal coordinate by $x$ and the Lagrangian particle label by $x_\rH$. The label is held fixed when differentiating a trajectory in time. Spatial derivatives of $\rX$ and of the transformed quantities are taken with respect to $x_\rH$, whereas derivatives of Eulerian quantities are taken with respect to $x$.} The scalar flow $\rX(t,\cdot):\mathbb{T}\xrightarrow{}\mathbb{T}$ is a well-defined $\rC^1$-diffeomorphism, provided that $\vbar$ is regular enough.
 {Integrating \eqref{eq: hydrostatic} in time gives the following integral representation of the flow $\rX$}
\begin{equation}
    \label{eq: hydrostatic2}
    \rX(t,x_\rH) = x_\rH + \int_0^t \vbar(s, \rX(s,x_\rH)) \d s \ \text{ for all } \ x_\rH \in \T \ \text{ and } \ t \in (0,T).
\end{equation}
For each $t\in (0,T)$ denote by $\mathrm{Y}(t,\cdot)=[\rX(t,\cdot)]^{-1}$ the inverse of $\rX(t,\cdot)$. Then we find
\begin{equation*}
    \partial_x \mathrm{Y}(t,\rX(t,x_\rH)) =  [ \partial_{x_\rH } \rX(t,x_\rH)]^{-1}.
\end{equation*}
To this end, we define $\mathrm{Z}(t,\cdot):=  [ \partial_{x_\rH } \rX(t,\cdot)]^{-1}$. With the above definition in mind, we establish the following properties of the hydrostatic Lagrangian transformation.

\begin{lem}\label{lem:ests of trafo}
Let $T>0$, $p,q \in (1,\infty)$, $v \in \E^v_{1,T}$ and $\rX$ be the flow associated with the averaged velocity $\vbar$ given in \eqref{eq: hydrostatic2}.
{ 
The constants below are uniform when the time horizon and
$\|v\|_{\E^v_{1,T}}$ are bounded above.
}
\begin{enumerate}[(a)]
    \item For all $t \in [0,T]$ we have $ \partial_{x_\rH }\rX(t,\cdot)>0$, therefore, the flow $\rX(t,\cdot)$ is invertible. Moreover, $\mathrm{Z}(t,\cdot)$ is well-defined for all $t \in [0,T]$. 
    \item There is $C > 0$, independent of $T$, such that
    \begin{equation*}
        \sup_{t \in (0,T)} \| \partial_{x_\rH }\rX(t,\cdot) - \mathrm{Id} \|_{\rL^\infty(\T)} \le C \cdot \sup_{t \in (0,T)} \| \partial_{x_\rH } \rX(t,\cdot) - \mathrm{Id} \|_{\rH^{1,q}(\T)} \le C T^{\nicefrac{1}{p'}},
    \end{equation*}
Here $ \mathrm{Id}$ denotes the scalar identity.
    \item There exists $C > 0$, independent of $T$, so that
    \begin{equation*}
        \begin{aligned}
            \| \mathrm{Z} \|_{\rH^{1,p}(0,T;\rH^{1,q}(\T))}
            + \| \mathrm{Z} \|_{\rL^\infty(0,T;\rH^{1,q}(\T))}
        + \| \partial_{x_\rH} \rX \|_{\rH^{1,p}(0,T;\rH^{1,q}(\T))}
            + \| \partial_{x_\rH} \rX \|_{\rL^\infty(0,T;\rH^{1,q}(\T))} \le C.
        \end{aligned}
    \end{equation*}

    \item Estimates similar to the ones given in (b) are also valid for $\mathrm{Z}$, namely,
    \begin{equation*}
        \sup_{t \in (0,T)} \| \mathrm{Z}(t,\cdot) - \mathrm{Id}\|_{\rH^{1,q}(\T)} \le C T^{\nicefrac{1}{p'}}
    \end{equation*}
    for some $T$-independent constant $C > 0$.
    \item There is $C > 0$, independent of $T$, such that
    \begin{equation*}
        \| \partial_{x_\rH } \mathrm{Z} \|_{\rL^\infty(0,T;\rL^q(\T))} \le C T^{\nicefrac{1}{p'}}.
    \end{equation*}
\end{enumerate}
\end{lem}

\begin{proof}

The proof of \autoref{lem:ests of trafo} is similar to that in the three-dimensional situation, see \cite{HIRZ:25}, and we only highlight the differences.
{ The first difference is that the range of $p$, $q$ extends to}
$p$, $q\in(1,\infty)$. The reason for this is that the embedding
$\rH^{1,q}(\T)\hookrightarrow\rL^\infty(\T)$ is true for all
$q>1$ and therefore the space
$\rH^{1,p}(0,T;\rH^{1,q}(\T))$ is a Banach algebra with respect
to multiplication for all $p$, $q\in(1,\infty)$.

We first show that $\rX(t,\cdot)$ is invertible for all
$t\in[0,T]$. In fact, differentiating \eqref{eq: hydrostatic}
{ with respect to the spatial variable and multiplying by}
$\exp(-\int_0^t\partial_x\vbar(s,\rX(s,\cdot))\,\d s)$,
we obtain
 {\begin{equation*}
 \dt\left[
 \exp\left(-\int_0^t\partial_x\vbar(s,\rX(s,\cdot))\,\d s\right)
 \cdot\partial_{x_\rH}\rX(t,\cdot)
 \right]=0,
\end{equation*}}
and therefore
\begin{equation*}
 \partial_{x_\rH}\rX(t,\cdot)
 =\exp\left(\int_0^t\partial_x\vbar(s,\rX(s,\cdot))\,\d s\right).
\end{equation*}
Since
{ $\partial_x\vbar\in
\rL^1(0,T;\rL^\infty(\T))$},
it follows that $\partial_{x_\rH}\rX(t,x_\rH)>0$ for all
$(t,x_\rH)\in[0,T]\times\T$.
{ 
By periodicity of $\vbar$ and uniqueness of the flow,
$\rX(t,x_\rH+1)=\rX(t,x_\rH)+1$ when $x_\rH$ is regarded as a real variable.
Together with $\partial_{x_\rH}\rX>0$, this shows that $\rX(t,\cdot)$
induces a bijection of $\T$ onto itself. The inverse function theorem
therefore gives a well-defined $\rC^1$ inverse $\mathrm{Y}(t,\cdot)$
for every $t\in[0,T]$.
} Moreover, by the representation
\begin{equation*}
 \mathrm{Z}(t,\cdot)
 =\frac{1}{\partial_{x_\rH}\rX(t,\cdot)},
\end{equation*}
it follows that $\mathrm{Z}(t,\cdot)$ is well-defined for all
$t\in[0,T]$.

\begingroup 
We now verify (b)--(e). Here the constants are uniform when
the time intervals are bounded above and
$\|v\|_{\E^v_{1,T}}$ remains bounded.
Indeed, differentiating \eqref{eq: hydrostatic2} once and twice
with respect to $x_\rH$, using the chain rule, a change of
variables and Gronwall's inequality, we obtain
\begin{equation*}
 \begin{aligned}
 \sup_{t\in[0,T]}
 \|\partial_{x_\rH}\rX(t,\cdot)-1\|_{\rH^{1,q}(\T)}
 \leq C\int_0^T
       \|\partial_x\vbar(s,\cdot)\|_{\rH^{1,q}(\T)}\,\d s\leq CT^{\nicefrac{1}{p'}}\|v\|_{\E^v_{1,T}},
 \end{aligned}
\end{equation*}
where $p'$ denotes the H\"older conjugate of $p$.
The embedding $\rH^{1,q}(\T)\hookrightarrow\rL^\infty(\T)$
therefore proves (b).
At the same time, it follows from \eqref{eq: hydrostatic2} that
\begin{equation*}
 \dt\partial_{x_\rH}\rX(t,x_\rH)
 =(\partial_x\vbar)(t,\rX(t,x_\rH))
   \cdot\partial_{x_\rH}\rX(t,x_\rH).
\end{equation*}
By the preceding estimate, the chain rule and the algebra
property of $\rH^{1,q}(\T)$, we also obtain
\begin{equation*}
 \|\dt\partial_{x_\rH}\rX\|_{\rL^p(0,T;\rH^{1,q}(\T))}
 \leq C\|\vbar\|_{\rL^p(0,T;\rH^{2,q}(\T))}
 \leq C\|v\|_{\E^v_{1,T}}.
\end{equation*}
Since $\partial_{x_\rH}\rX$ is strictly positive, the
representation of $\mathrm{Z}$ and
\begin{equation*}
 \dt\mathrm{Z}(t,x_\rH)
 =-(\partial_x\vbar)(t,\rX(t,x_\rH))
   \cdot\mathrm{Z}(t,x_\rH)
\end{equation*}
then imply
\begin{equation*}
 \begin{aligned}
 \|\partial_{x_\rH}\rX\|_{\rH^{1,p}(0,T;\rH^{1,q}(\T))}
 +\|\partial_{x_\rH}\rX\|_{\rL^\infty(0,T;\rH^{1,q}(\T))}
 +\|\mathrm{Z}\|_{\rH^{1,p}(0,T;\rH^{1,q}(\T))}
 +\|\mathrm{Z}\|_{\rL^\infty(0,T;\rH^{1,q}(\T))}
 \leq C,
 \end{aligned}
\end{equation*}
which proves (c).
Finally, the identities
\begin{equation*}
 \mathrm{Z}-\mathrm{Id}
 =-\mathrm{Z}\cdot(\partial_{x_\rH}\rX-\mathrm{Id}),
 \quad
 \partial_{x_\rH}\mathrm{Z}
 =-\mathrm{Z}^2\cdot\partial_{x_\rH}^2\rX
\end{equation*}
and the preceding estimates yield
\begin{equation*}
 \begin{aligned}
 \|\mathrm{Z}-\mathrm{Id}\|_{\rL^\infty(0,T;\rH^{1,q}(\T))}
 +\|\partial_{x_\rH}\mathrm{Z}\|_{\rL^\infty(0,T;\rL^q(\T))}
 \leq
 C\|\partial_{x_\rH}\rX-\mathrm{Id}\|_{\rL^\infty(0,T;\rH^{1,q}(\T))}
 \leq CT^{\nicefrac{1}{p'}}\|v\|_{\E^v_{1,T}}.
 \end{aligned}
\end{equation*}
This proves (d) and (e).
\endgroup
\end{proof}
\noindent
We now consider the change of variables $(t,x_\rH,y) \to (t,\rX(t,x_\rH),y)$ and the new quantities
\begin{equation*}
   \zeta(t, x_\rH):=\xi( t,\rX(t,x_\rH)), \enspace{V(t,x_\rH,y):=v(t,\rX(t,x_\rH),y)} \ \text{ and }\ W(t,x_\rH,y):=w(t,\rX(t,x_\rH),y).
\end{equation*}
In particular, the unknowns in Eulerian variables are recovered using the inverse transformation $\mathrm{Y}$ in the following way 
\begin{equation*}
    \xi(t,x)=\zeta(t,\mathrm{Y}(t,x)), \enspace v(t,x,y)=V(t,\mathrm{Y}(t,x),y) \ \text{ and } \ w(t,x,y)=W(t,\mathrm{Y}(t,x),y).
\end{equation*}
{ 
The chain rule gives
$\dt V=(\dt v+\vbar\,\partial_xv)\circ\rX$ and
$(\partial_xv)\circ\rX=\mathrm{Z}\partial_{x_\rH}V$.
Thus the remaining horizontal convection is
$(V-\bar V)\mathrm{Z}\partial_{x_\rH}V$.
}
With this change of variables the transformed system is given by
\begin{equation}
	\left\{
	\begin{aligned}
       \dt \zeta + \xi_0 \cdot \partial_{x_\rH }\bar{V} &=F_1(\zeta, V), &&\text{ on }\T \times (0,T), \\
       \dt  V - \frac{\nu}{\xi_0} \partial_{x_\rH x_\rH } V - \frac{\mu}{\xi_0} \partial_{yy} V  &= F_2(\zeta, V), &&\text{ on } \Omega \times (0,T),  \\
      \partial_y V &=0 , &&\text{ on } (\Gamma_u \cup \Gamma_b) \times (0,T), \\
        (\zeta, V)|_{t=0} &=(\xi_0, v_0),  
	\end{aligned}
	\right. 
	\label{eq: CPE lagrange}
\end{equation}
{ where the right-hand sides $F_1$ and $F_2$ are given by}
\begin{equation}
    \begin{aligned}
        \label{eq:nonlinearities}
        F_1(\zeta,V)&= -(\zeta- \xi_0) \cdot \partial_{x_\rH }\bar{V} - \zeta \cdot \partial_{x_\rH }\bar{V} \cdot (\mathrm{Z}- \mathrm{Id} ),\\
        F_2(\zeta,V)&=\frac{ {\nu}}{\xi_0} \bigl( \partial_{x_\rH x_\rH }V \cdot (\mathrm{Z}- \mathrm{Id}) \cdot  \mathrm{Z} +
        \partial_{x_\rH x_\rH } V \cdot  (\mathrm{Z}- \mathrm{Id})+ \mathrm{Z} \cdot \partial_{x_\rH } V \cdot \partial_{x_\rH }\mathrm{Z} \Big) 
        +\big (1 -  \frac{\zeta}{\xi_0} \big )(\dt V ) \\& \quad -\frac{\zeta}{\xi_0} \bigl ( (V-\bar{V}) \cdot \partial_{x_\rH } V \cdot \mathrm{Z}   {+} 
        (W \cdot  \partial_y V) \bigr ) - \frac{\partial_{x_\rH }(\zeta^\gamma) \cdot  \mathrm{Z}}{\xi_0}. \\
        \end{aligned}
\end{equation}
{ 
Finally, $W$ is determined diagnostically by transforming
\eqref{eq:w}, which yields
\begin{equation*}
 \zeta W
 =-\mathrm{Z}\int_0^y
 \partial_{x_\rH}\bigl(\zeta(V-\bar{V})\bigr)\,\d y'.
\end{equation*}
}

\section{Local well-posedness}\label{sec:local}
\noindent
\begingroup 
The aim of this section is first to establish local well-posedness of
\eqref{eq: CPE lagrange} in Lagrangian coordinates and then to deduce the
corresponding result for \eqref{eq: CPE simplified} in Eulerian coordinates.
Throughout this section, we write $x$ instead of $x_\rH$ for the
Lagrangian horizontal coordinate to simplify the notation. When returning
to Eulerian variables, $x$ denotes the Eulerian horizontal coordinate.

\begin{lem}[Local well-posedness in Lagrangian coordinates]\label{lem: local lagrange} \mbox{} \\
Let $T>0$ and assume that $p$, $q$ and $(\xi_0,v_0)$ satisfy
\autoref{asu: data}. Then there exists $0<a=a(\xi_0,v_0)\leq T$ such that
\eqref{eq: CPE lagrange} admits a unique, strong solution
$(\zeta,V)\in\E_{1,a}$ that depends continuously on the data and satisfies
$M_1^\ast\leq\zeta\leq M_2^\ast$ in $[0,a]\times\T$ for constants
$M_1^\ast$, $M_2^\ast>0$.
Moreover, the solution exists on a maximal time interval
$[0,a_{\mathrm{max}})$, where $0<a_{\mathrm{max}}\leq T$ and
$(\zeta,V)\in\E_{1,t}$ for every $0<t<a_{\mathrm{max}}$.
If $a_{\mathrm{max}}<T$, then
\begin{equation*}
 \lim_{t\to a_{\mathrm{max}}}
 \| (\zeta,V)\|_{\E_{1,t}}=\infty.
\end{equation*}
\end{lem}

Assuming \autoref{lem: local lagrange}, we return to Eulerian coordinates.
By \autoref{lem:ests of trafo}, the flow map $\rX(t,\cdot)$ is a
$\rC^1$-diffeomorphism of $\T$ for every $t<a_{\mathrm{max}}$.
Letting $\mathrm{Y}(t,\cdot)=[\rX(t,\cdot)]^{-1}$, we define
\begin{equation*}
 \xi(t,x)=\zeta(t,\mathrm{Y}(t,x))
 \quad\text{and}\quad
 v(t,x,y)=V(t,\mathrm{Y}(t,x),y).
\end{equation*}
The change of variables gives a solution $(\xi,v)$ of
\eqref{eq: CPE simplified} subject to \eqref{eq:bc}, with $w$ determined
by \eqref{eq:w}. The transformation estimates and the chain rule yield,
for every $0<t<a_{\mathrm{max}}$,
\begin{equation*}
 \xi\in\rL^\infty(0,t;\rH^{1,q}(\T))
       \cap\rH^{1,p}(0,t;\rL^q(\T))
 \quad\text{and}\quad
 v\in\E^v_{1,t}.
\end{equation*}
Uniqueness and continuous dependence follow from the corresponding
properties in Lagrangian coordinates.

To transfer the continuation criterion, suppose that
$\|\xi\|_{\rL^\infty(0,t;\rH^{1,q}(\T))}
+\|v\|_{\E^v_{1,t}}$ remains bounded as $t\to a_{\mathrm{max}}$.
Then the constants in the transformation estimates are uniform by
\autoref{lem:ests of trafo}. The continuity equation and
$\partial_x\vbar\in\rL^1(0,a_{\mathrm{max}};\rL^\infty(\T))$
also ensure that the density remains uniformly positive.
Since the hydrostatic Lagrangian transformation converts the material
derivative into a time derivative, the continuity equation gives
\begin{equation*}
 \dt\zeta(t,x)
 =\bigl(\dt\xi+\vbar\cdot\partial_x\xi\bigr)(t,\rX(t,x))
 =-\bigl(\xi\,\partial_x\vbar\bigr)(t,\rX(t,x)).
\end{equation*}
The algebra property of $\rH^{1,q}(\T)$ therefore implies
\begin{equation*}
 \|\dt\zeta\|_{\rL^p(0,t;\rH^{1,q}(\T))}
 \leq C\|\xi\|_{\rL^\infty(0,t;\rH^{1,q}(\T))}
        \|v\|_{\rL^p(0,t;\rH^{2,q}(\Omega))}.
\end{equation*}
The same transformation estimates control
$\|\zeta\|_{\rL^\infty(0,t;\rH^{1,q}(\T))}$ and
$\|V\|_{\E^v_{1,t}}$. Hence $\|(\zeta,V)\|_{\E_{1,t}}$ remains
bounded, and the continuation criterion in
\autoref{lem: local lagrange} implies $a_{\mathrm{max}}=T$.
We have thus deduced the following result.

\begin{prop}[Local well-posedness in Eulerian coordinates]\label{lem: local} \mbox{} \\
Let $T>0$ and assume that $p$, $q$ and $(\xi_0,v_0)$ satisfy
\autoref{asu: data}. Then there exists $0<a=a(\xi_0,v_0)\leq T$ such that
\eqref{eq: CPE simplified} subject to \eqref{eq:bc} admits a unique,
strong solution $(\xi,v)$ satisfying
\begin{equation*}
 \xi\in\rL^\infty(0,a;\rH^{1,q}(\T))
       \cap\rH^{1,p}(0,a;\rL^q(\T))
 \quad\text{and}\quad
 v\in\E^v_{1,a}.
\end{equation*}
The solution depends continuously on the data and satisfies
$M_1^\ast\leq\xi\leq M_2^\ast$ in $[0,a]\times\T$ for constants
$M_1^\ast$, $M_2^\ast>0$. Moreover, it exists on a maximal time interval
$[0,a_{\mathrm{max}})$, where $0<a_{\mathrm{max}}\leq T$.
If $a_{\mathrm{max}}<T$, then
\begin{equation*}
 \lim_{t\to a_{\mathrm{max}}}
 \bigl(
 \|\xi\|_{\rL^\infty(0,t;\rH^{1,q}(\T))}
 +\|v\|_{\E^v_{1,t}}
 \bigr)=\infty.
\end{equation*}
In particular, if this limit is finite, then $a_{\mathrm{max}}=T$.
\end{prop}
\noindent
{ Therefore, to establish local well-posedness as described in the above proposition,
it remains to show} \autoref{lem: local lagrange}. This is done in the following.
To this end, we study the linearized system associated with
\eqref{eq: CPE lagrange}. More precisely, we investigate the following
set of equations.
\endgroup
\begin{equation}
	\left\{
	\begin{aligned}
       \dt \zeta + \xi_0 \cdot \partial_x \bar{V} &=f_1, &&\text{ on }\T \times (0,T), \\
       \dt  V - \frac{\nu}{\xi_0} \partial_{xx} V - \frac{\mu}{\xi_0} \partial_{yy} V  &= f_2, &&\text{ on } \Omega \times (0,T),  \\
      \partial_y V &=0 , &&\text{ on } (\Gamma_u \cup \Gamma_b) \times (0,T), \\
        (\zeta, V)|_{t=0} &=(\xi_0, v_0),  
	\end{aligned}
	\right. 
	\label{eq: CPE lagrange linear}
\end{equation}
where $f_1$ and $f_2$ are given functions. Concerning well-posedness, the following result holds true.

\begin{prop}[Well-posedness of the linearized system \eqref{eq: CPE lagrange linear}]\label{prop: lin system} \mbox{} \\
  Let $T>0$ and assume that  $p$, $q$ and $(\xi_0,v_0)$ satisfy \autoref{asu: data} and that $(f_1,f_2) \in \E_{0,T}$. Then
  there is a unique, strong solution $(\zeta,V) \in \E_{1,T}$ satisfying 
\begin{equation*}
    \| (\zeta,V) \|_{\E_{1,T}} \leq C \bigl ( \|\xi_0\|_{\rH^{1,q}(\T)} + \| v_0\|_{\rB_{qp}^{2(1-\nicefrac{1}{p})}(\Omega)} + \| (f_1,f_2)\|_{\E_{0,T}} \bigr )
\end{equation*}
for some constant $C>0$.

\end{prop}

\begin{proof}
    To solve the linearized system \eqref{eq: CPE lagrange linear}, we first solve \eqref{eq: CPE lagrange linear}$_2$ and obtain $\zeta$ by solving an ordinary differential equation. We associate with the left-hand side of \eqref{eq: CPE lagrange linear}$_2$ the two-dimensional version of the hydrostatic Lam\'e operator, introduced in \cite{HIRZ:25}, as follows: Define the differential operator 
    \begin{equation*}
        \mathcal{A}(x,y,D):= \frac{\nu}{\xi_0}\partial_{xx} + \frac{\mu}{\xi_0}\partial_{yy}
    \end{equation*}
    subject to homogeneous Neumann boundary conditions. For $q \in (1,\infty)$ consider the $\rL^q$-realization of $\mathcal{A}$ given by
    \begin{equation*}
       A_{\mathrm{HL},q}v =\cA v, \ \D(A_{\mathrm{HL},q}):= \{ v \in \rH^{2,q}(\Omega) \colon (\partial_y v)|_{\Gamma_u \cup \Gamma_b} =0\}.
    \end{equation*}
    We call $A_{\mathrm{HL},q}$ the two-dimensional \emph{hydrostatic Lam\'e operator}. \autoref{asu: data} and Sobolev embeddings imply that $\xi_0^{-1}$ is H\"older {continuous}. Therefore, following
    the strategy in \cite[Section 4]{HIRZ:25}, we see that $-A_{\mathrm{HL},q}+\omega$ admits a bounded $\mathcal{H}^\infty$-calculus on $\rL^q(\Omega)$ of angle strictly less than $\pi/2$.
    In particular, the shifted, two-dimensional hydrostatic Lam\'e operator $-A_{\mathrm{HL},q}+\omega$ has the property of maximal $\rL^p$-regularity, which concludes the
    well-posedness of \eqref{eq: CPE lagrange linear}$_2$ since we are considering a finite time $0<T< \infty$.
{ 
Finally,
$\zeta(t)=\xi_0+\int_0^t(f_1-\xi_0\partial_x\bar V)\,\d s$.
The algebra property of $\rH^{1,q}(\T)$ and the velocity estimate
give the asserted density regularity and the full linear estimate.
}
    \end{proof}

\noindent
Next, we establish estimates of the non-linear terms $F_1$ and $F_2$ given in \eqref{eq:nonlinearities}.
{ 
Fix $0<\tau<1$ and initial data satisfying \autoref{asu: data}.
By \autoref{prop: lin system}, let $V^\ast\in\E^v_{1,\tau}$ be the
solution of \eqref{eq: CPE lagrange linear}$_2$ with $f_2=0$ and
$V^\ast(0)=v_0$. We use the same notation for its restriction to $(0,T)$.
Since the norm of $\E^v_{1,T}$ consists of time integral norms, it holds that
$\|V^\ast\|_{\E^v_{1,T}}\to0$ as $T\to0$.
}
\begin{lem}\label{lem:nonlinearestimates}
\begingroup 
Let $0<\tau<1$, $p,q\in[2,\infty)$ and $0<r\leq1$, and let $V^\ast$
be as above. For $T\in(0,\tau]$, define the solution ball $ \mathbb{B}_r$ by 
\begin{equation*}
 \begin{aligned}
 \mathbb{B}_r\coloneqq\bigl\{(\zeta,V)\in\E_{1,T}:\;
 \zeta(0)=\xi_0,\quad V(0)=v_0,\quad \|\zeta-\xi_0\|_{\rH^{1,p}(0,T;\rH^{1,q}(\T))}
 +\|V-V^\ast\|_{\E^v_{1,T}}\leq r\bigr\}.
 \end{aligned}
\end{equation*}
Then there exist $\delta>0$, depending only on $p$ and $q$, and $C>0$,
depending on $p$, $q$, $\tau$, the fixed initial data and the fixed
coefficients, such that, for all sufficiently small $T\in(0,\tau]$, { one has} 
\begin{equation*}
 \begin{aligned}
 \|F_1(\zeta,V)\|_{\rLp(0,T;\rH^{1,q}(\T))}
 &\leq CT^\delta\|V\|_{\E^v_{1,T}},\\
 \|F_2(\zeta,V)\|_{\E^v_{0,T}}
 &\leq CT^\delta\bigl(
 \|V\|_{\E^v_{1,T}}+(1+\|V-V^\ast\|_{\E^v_{1,T}})^2\bigr)
 \end{aligned}
\end{equation*}
for every $(\zeta,V)\in\mathbb{B}_r$. 
\endgroup
\end{lem}

\begin{proof}
     First, notice that by Sobolev embedding and by  H\"older's inequality we obtain
 \begin{equation}
   \begin{aligned}\label{eq:zetaestimate}
        \| \zeta \|_{\rLp(0,T; \rH^{1,q}(\T))} &\leq C  T^{\nicefrac{1}{p}}, \quad \| \zeta - \xi_0 \|_{\rL^\infty(0,T;\rH^{1,q}(\T))}
        \leq C T^{\nicefrac{1}{p'}} \quad \text{and}  \quad  \| \zeta \|_{\rL^\infty(0,T;\rH^{1,q}(\T))} \leq C,
        \end{aligned}
    \end{equation}
    { for $(\zeta,V)\in\mathbb{B}_r$, since
$\zeta(0)=\xi_0$ and
$\|\dt\zeta\|_{\rLp(0,T;\rH^{1,q}(\T))}\leq r$.
Choosing $T$ sufficiently small such that
$CT^{\nicefrac{1}{p'}}r\leq \frac{M_1}{2}$, we obtain
\begin{equation*}
 0<\frac{M_1}{2}
 \leq \xi_0(x)-CT^{\nicefrac{1}{p'}}r
 \leq \zeta(t,x)
 \leq \xi_0(x)+CT^{\nicefrac{1}{p'}}r
 \leq 2M_2,
 \quad (t,x)\in[0,T]\times\T.
\end{equation*}}
 In view of $\rH^{1,q}(\T)$ being a Banach algebra for $q\in (1 ,\infty)$, the above estimate \eqref{eq:zetaestimate} and \autoref{lem:ests of trafo} yield that 
    \begin{equation*}
        \begin{aligned}
            \| F_1 \|_{\rLp(0,T;\rH^{1,q}(\T))} &\leq  \| \zeta -\xi_0\|_{\rL^\infty (0,T;\rH^{1,q}(\T))} \|\partial_x \bar{V} \|_{\rLp (0,T;\rH^{1,q}(\T))} \\
            & \quad + \| \zeta \|_{\rL^\infty(0,T;\rH^{1,q}(\T))}\| \mathrm{Z - \mathrm{Id}} \|_{\rL^\infty(0,T;\rH^{1,q}(\T))}\|  \bar{V}\|_{\rLp(0,T;\rH^{2,q}(\T))} \\
           &\leq C T^{\nicefrac{1}{p'}} \| V \|_{\E^v_{1,T}}.
        \end{aligned}
    \end{equation*}
    Concerning the non-linear term $F_2$, we first estimate
    \begin{equation*}
        \begin{aligned}
            &\|\frac{ {\nu}}{\xi_0} \bigl( \partial_{xx}V \cdot (\mathrm{Z}- \mathrm{Id}) \cdot  \mathrm{Z} +
        \partial_{xx} V \cdot  (\mathrm{Z}- \mathrm{Id}) \Big) \|_{\rLp(0,T;\rLq(\Omega))} \\ &\leq C \| \partial_{xx}V \|_{\rLp(0,T;\rLq(\Omega))} \| \mathrm{Z} - \mathrm{Id} \|_{\rL^\infty(0,T;\rL^\infty(\T))} \bigl ( 1 + \| \mathrm{Z} \|_{\rL^\infty(0,T;\rL^\infty(\T))} \bigr ) \leq C T^{\nicefrac{1}{p'}} \| V \|_{\E^v_{1,T}}.
        \end{aligned}
    \end{equation*}
    Next, observe that 
    \begin{equation*}
        \| \mathrm{Z} \cdot \partial_x V \cdot \partial_x \mathrm{Z} \|_{\rLp(0,T;\rLq(\Omega))} \leq C  \| \mathrm{Z} \|_{\rL^\infty(0,T;\rL^\infty(\T))} \| \partial_x V \|_{\rLp_t \rL^\infty_x \rLq_y} \| \partial_x \mathrm{Z}\|_{\rL^\infty(0,T;\rLq(\T))} \leq C T^{\nicefrac{1}{p'}} \| V \|_{\E^v_{1,T}},
    \end{equation*}
  where we used the embedding $\rH^{1,q}(\T) \hookrightarrow \rL^\infty(\T)$, which is true whenever $q \in (1,\infty)$. To control the term including the time derivative, we estimate
    \begin{equation*}
        \| \big (1 -  \frac{\zeta}{\xi_0} \big )(\dt V ) \|_{\rLp(0,T;\rLq(\Omega))} \leq C \| \zeta - \xi_0 \|_{\rL^\infty(0,T;\rH^{1,q}(\T))} \| V \|_{\rH^{1,p}(0,T;\rLq(\Omega))}
        \leq C  T^{\nicefrac{1}{p'}}\| V \|_{\E^v_{1,T}}.
    \end{equation*}
    \begingroup 
Setting $\tilde V=V-\bar V$, we first use the trace embedding
$\rB_{qp}^{2(1-\nicefrac{1}{p})}(\Omega)\hookrightarrow\rH^{1,q}(\Omega)$,
valid for $p,q\geq2$. Applied to $V^\ast$ on $(0,\tau)$ and to
$V-V^\ast$ with zero initial value, it gives uniformly in $T$
\begin{equation*}
 \|V\|_{\rL^\infty(0,T;\rH^{1,q}(\Omega))}
 \leq C\bigl(1+\|V-V^\ast\|_{\E^v_{1,T}}\bigr).
\end{equation*}
Choose $\theta=(1+1/q)/2$ and $\delta=(1-\theta)/p>0$.
Spatial interpolation and H\"older's inequality in time yield
\begin{equation*}
 \begin{aligned}
 \|V\|_{\rLp(0,T;\rH^{1+\theta,q}(\Omega))}
 &\leq CT^\delta
 \|V\|_{\rL^\infty(0,T;\rH^{1,q}(\Omega))}^{1-\theta}
 \|V\|_{\rLp(0,T;\rH^{2,q}(\Omega))}^{\theta}\\
 &\leq CT^\delta\bigl(1+\|V-V^\ast\|_{\E^v_{1,T}}\bigr).
 \end{aligned}
\end{equation*}
Since $\theta>1/q$, Sobolev and mixed derivative embeddings give
\begin{equation*}
 \|\partial_xV\|_{\rLp(0,T;\rL^{2q}(\Omega))}
 +\|\partial_yV\|_{\rLp_t\rL^\infty_x\rLq_y}
 \leq C\|V\|_{\rLp(0,T;\rH^{1+\theta,q}(\Omega))}.
\end{equation*}
Consequently, the horizontal convection satisfies
\begin{equation*}
 \begin{aligned}
 \|\frac{\zeta}{\xi_0}\tilde V\cdot\partial_xV\cdot\mathrm Z
 \|_{\rLp(0,T;\rLq(\Omega))}
 &\leq C\|V\|_{\rL^\infty(0,T;\rL^{2q}(\Omega))}
             \|\partial_xV\|_{\rLp(0,T;\rL^{2q}(\Omega))}\\
 &\leq CT^\delta\bigl(1+\|V-V^\ast\|_{\E^v_{1,T}}\bigr)^2.
 \end{aligned}
\end{equation*}
For the vertical convection, the transformed version of \eqref{eq:w}
gives $\zeta\partial_yW=-\mathrm Z\partial_x(\zeta\tilde V)$ and
$W|_{y=0}=0$. Using the one-dimensional algebra property, we obtain
\begin{equation*}
 \begin{aligned}
 \|\zeta\partial_yW\|_{\rL^\infty_t\rLq_x\rL^1_y}
 &\leq C\|\mathrm Z\|_{\rL^\infty_t\rL^\infty_x}
          \|\partial_x(\zeta\tilde V)\|_{\rL^\infty_t\rLq_x\rL^1_y}\\
 &\leq C\|\zeta\|_{\rL^\infty_t\rH^{1,q}_x}
          \|V\|_{\rL^\infty(0,T;\rH^{1,q}(\Omega))}
 \leq C\bigl(1+\|V-V^\ast\|_{\E^v_{1,T}}\bigr).
 \end{aligned}
\end{equation*}
It follows that
\begin{equation*}
 \begin{aligned}
 \|\frac{\zeta}{\xi_0}W\cdot\partial_yV
 \|_{\rLp(0,T;\rLq(\Omega))}
 &\leq C\|\zeta\partial_yW\|_{\rL^\infty_t\rLq_x\rL^1_y}
          \|\partial_yV\|_{\rLp_t\rL^\infty_x\rLq_y}\\
 &\leq CT^\delta\bigl(1+\|V-V^\ast\|_{\E^v_{1,T}}\bigr)^2.
 \end{aligned}
\end{equation*}
\endgroup
    Finally, observe that
    \begin{equation*}
        \| \frac{\partial_x( \zeta^\gamma) \cdot  \mathrm{Z}}{\xi_0} \|_{\rLp(0,T;\rLq(\Omega))} \leq C \| \zeta^{\gamma-1}\partial_x \zeta \|_{\rLp(0,T;\rLq(\Omega))} \leq C T^{\nicefrac{1}{p}}.
    \end{equation*}
{ Since $\delta\leq\min\{1/p,1/p'\}$, the preceding
estimates prove the assertions.}
\end{proof}
\noindent
\begingroup 
It remains to prove the estimate on differences.
For $(\zeta_i,V_i)\in\mathbb{B}_r$, $i=1,2$, the common initial
values and the transformation estimates give
\begin{equation*}
 \begin{aligned}
 \|\zeta_1-\zeta_2\|_{\rL^\infty(0,T;\rH^{1,q}(\T))}
 &\leq T^{\nicefrac{1}{p'}}
 \|\zeta_1-\zeta_2\|_{\rH^{1,p}(0,T;\rH^{1,q}(\T))},\\
 \|\mathrm{Z}_1-\mathrm{Z}_2\|_{\rL^\infty(0,T;\rH^{1,q}(\T))}
 &\leq CT^{\nicefrac{1}{p'}}
 \|V_1-V_2\|_{\E^v_{1,T}}.
 \end{aligned}
\end{equation*}
We estimate differences of products by writing
$A_1B_1-A_2B_2=(A_1-A_2)B_1+A_2(B_1-B_2)$
and applying the preceding product and interpolation estimates.
For example, for the term containing the time derivative, we have
\begin{equation*}
 \begin{aligned}
 \left(1-\frac{\zeta_1}{\xi_0}\right)\dt V_1
  -\left(1-\frac{\zeta_2}{\xi_0}\right)\dt V_2
=\left(1-\frac{\zeta_1}{\xi_0}\right)\dt(V_1-V_2)
  -\frac{\zeta_1-\zeta_2}{\xi_0}\dt V_2.
 \end{aligned}
\end{equation*}
Since $\zeta_1-\xi_0$ and $\zeta_1-\zeta_2$ have zero initial
values, the bounds on $\mathbb{B}_r$ give
\begin{equation*}
 \|\left(1-\frac{\zeta_1}{\xi_0}\right)\dt V_1
  -\left(1-\frac{\zeta_2}{\xi_0}\right)\dt V_2\|_{\E^v_{0,T}}
 \leq CT^{\nicefrac{1}{p'}}
 \|(\zeta_1-\zeta_2,V_1-V_2)\|_{\E_{1,T}}.
\end{equation*}
Estimating the remaining differences in the same way, using
their zero initial values and the preceding interpolation
estimates, we obtain the following result.

\begin{cor}\label{cor contraction}
Under the assumptions of \autoref{lem:nonlinearestimates}, let
$(\zeta_i,V_i)\in\mathbb{B}_r$, $i=1,2$.
There exists $C>0$, independent of sufficiently small $T$ and
$r\in(0,1]$, such that
\begin{equation*}
 \begin{aligned}
 \|F_1(\zeta_1,V_1)-F_1(\zeta_2,V_2)\|_{\rLp(0,T;\rH^{1,q}(\T))}+
 \|F_2(\zeta_1,V_1)-F_2(\zeta_2,V_2)\|_{\E^v_{0,T}}
 \leq CT^\delta
 \|(\zeta_1-\zeta_2,V_1-V_2)\|_{\E_{1,T}},
 \end{aligned}
\end{equation*}
where $\delta>0$ is as in \autoref{lem:nonlinearestimates}.
\end{cor}
\endgroup
\noindent
{We are now in a position to prove \autoref{lem: local lagrange}.}

\begingroup 
\begin{proof}[Proof of \autoref{lem: local lagrange}]
Let $p,q\in[2,\infty)$. We use the reference solution $V^\ast$
and the ball $\mathbb{B}_r$ introduced in
\autoref{lem:nonlinearestimates}, and fix $r\in(0,1]$.
Given $(\zeta_1,V_1)\in\mathbb{B}_r$, we denote by
\begin{equation*}
 (\zeta,V)\coloneqq\Psi(\zeta_1,V_1)\in\E_{1,T}
\end{equation*}
the solution to \eqref{eq: CPE lagrange linear} with right-hand
sides $F_1(\zeta_1,V_1)$ and $F_2(\zeta_1,V_1)$, guaranteed by
\autoref{prop: lin system} and \autoref{lem:nonlinearestimates}.

To show that $\Psi$ is a self-map, subtract the reference pair
$(\xi_0,V^\ast)$ from the linearized system. The resulting
system has zero initial values and right-hand sides
$F_1(\zeta_1,V_1)-\xi_0\partial_x\bar V^\ast$ and
$F_2(\zeta_1,V_1)$. Hence,
\begin{equation*}
 \begin{aligned}
 \|\zeta-\xi_0\|_{\rH^{1,p}(0,T;\rH^{1,q}(\T))}
   +\|V-V^\ast\|_{\E^v_{1,T}}
 &\leq C\bigl(
 \|F_1(\zeta_1,V_1)\|_{\rLp(0,T;\rH^{1,q}(\T))}
 +\|F_2(\zeta_1,V_1)\|_{\E^v_{0,T}}
 +\|V^\ast\|_{\E^v_{1,T}}\bigr)\\
 &\leq C\|V^\ast\|_{\E^v_{1,T}}
 +CT^\delta\bigl(\|V^\ast\|_{\E^v_{1,T}}+r+(1+r)^2\bigr)
 \leq r
 \end{aligned}
\end{equation*}
for sufficiently small $T$, since
$\|V^\ast\|_{\E^v_{1,T}}\to0$ as $T\to0$.
Thus $\Psi$ maps $\mathbb{B}_r$ into itself.

For two inputs in $\mathbb{B}_r$, the difference of their images
has zero initial values. Therefore, \autoref{prop: lin system}
and \autoref{cor contraction} yield
\begin{equation*}
 \|\Psi(\zeta_1,V_1)-\Psi(\zeta_2,V_2)\|_{\E_{1,T}}
 \leq CT^\delta
 \|(\zeta_1-\zeta_2,V_1-V_2)\|_{\E_{1,T}}.
\end{equation*}
Decreasing $T$ further so that $CT^\delta<1$, Banach's
fixed-point theorem gives a unique solution of
\eqref{eq: CPE lagrange} in $\mathbb{B}_r$.

Continuation gives a maximal interval $[0,a_{\mathrm{max}})$.
Indeed, if the solution norm remains finite at a finite endpoint,
the time traces exist. Moreover, the identity
$\zeta\,\partial_x\rX=\xi_0$, together with the resulting upper
bounds for $\zeta$ and $\partial_x\rX$, gives positive lower
bounds for both quantities. The solution can therefore be
restarted at that endpoint. At each restart the new local flow starts
from the identity; composing it with the previous flow recovers the
original particle labels. Consequently, if $a_{\mathrm{max}}<T$, then
\begin{equation*}
 \lim_{\tau\to a_{\mathrm{max}}}
 \int_0^\tau
 \Big(
 \|\partial_t\zeta(t)\|_{\rH^{1,q}(\T)}^p
 +\|\zeta(t)\|_{\rH^{1,q}(\T)}^p
 +\|\partial_tV(t)\|_{\rL^q(\Omega)}^p
 +\|V(t)\|_{\rH^{2,q}(\Omega)}^p
 \Big)\,\d t
 =\infty.
\end{equation*}
\end{proof}
\endgroup
\section{Global A-priori estimates}
\label{sec: a priori}
\noindent
{ 
Throughout this section, we assume that $p=q=2$ and that
$(\xi_0,v_0)$ satisfy \autoref{asu: data}. Fix an arbitrary finite upper
time horizon. The estimates below hold on every compact interval
$[0,T]$ contained in the maximal existence interval of the local
solution of \eqref{eq: CPE simplified} subject to \eqref{eq:bc}.
Their bounds depend on the data and the fixed upper time horizon,
and remain uniform as $T$ approaches a finite maximal endpoint.
} The continuity equation and the momentum equation imply  that mass and momentum are conserved, namely, 
\begin{equation}
    \label{eq: mass momentum conservation}
    \int_\T \xi(t)  = \int_\T \xi_0  \ \text{ and }\ \int_\Omega (\xi v)(t)  = \int_\Omega \xi_0 v_0  \ \text{ for all }\ t \in [0,T].
\end{equation}
Next, we establish uniform bounds in the energy space $\rL^\infty_t \rL^2_x \cap \rL^2_t \rH^1_x$.
\begin{lem}[Energy estimates for $(\xi,v)$]\label{lem: energy}\mbox{}\\
Let $\mathrm{E}$ denote the total energy of the system \eqref{eq: CPE simplified}, namely, 
 \begin{equation*}
            \mathrm{E}(t) \coloneqq \int_\Omega \bigl ( \tfrac{1}{2}\,\xi |v|^2 + \mathrm{e}(\xi) \bigr ) \ \text{ with }\,\ \mathrm{e}(\xi) =\begin{cases}
\xi\log\xi+1-\xi, & \gamma=1,\\[2mm]
\dfrac{\xi^\gamma}{\gamma-1}+1-\xi, & \gamma>1.
\end{cases}        \end{equation*}
        Then the following energy balance holds true
         \begin{equation*}
            \mathrm{E}(t) + \int_0^t \mu \|  \nabla v \|^2_{2}  +\mu' \|  \partial_x v \|^2_{2}\,\d s= \mathrm{E}(0) \ \text{ for all }\ t \in  [0,T].
        \end{equation*}
\end{lem}
\begin{proof}
    Taking inner products of \eqref{eq: CPE simplified}$_2$ with $v$ yields in view of integration by parts 
    \begin{equation*}
        \frac{1}{2} \dt \int_\Omega \xi v^2 -\frac{1}{2} \int_\Omega \bigl (\dt \xi  {+}\partial_x (\xi v)  {+}\partial_y (\xi w) \bigr )v^2 +  \mu \|  \nabla v \|^2_{2}  +\mu' \|  \partial_x v \|^2_{2}  + \int_{\T}\partial_x (\xi^\gamma) \cdot \bar v =0.  
    \end{equation*}
    Noticing that $\int_\T \dt \mathrm{e} = \int_\T \partial_x (\xi^\gamma) \cdot \vbar$ and using the equation of continuity yields
    \begin{equation*}
         \frac{1}{2} \dt \| \sqrt{\xi}v \|^2_2 + \dt  \int_\T \mathrm{e} +  \mu \|  \nabla v \|^2_{2}  +\mu' \|  \partial_x v \|^2_{2}   =0. 
    \end{equation*}
    Integration in time concludes the claimed energy balance.
\end{proof}
\noindent
\begin{rem}
 { 
The affine term $1-\xi$ in $\mathrm{e}$ does not change the energy
balance, because $\int_\T(1-\xi)$ is constant. In both cases,
$\xi\mathrm{e}'(\xi)-\mathrm{e}(\xi)=\xi^\gamma-1$, and hence
\begin{equation*}
 \dt\int_\T\mathrm{e}(\xi)\,\d x
 =-\int_\T\xi^\gamma\partial_x\vbar\,\d x
 =\int_\T\partial_x(\xi^\gamma)\vbar\,\d x.
\end{equation*}
}   
\end{rem}

\noindent
Since $\xi=\xi(t,x)$ is independent of $y$, the vertical velocity $w$ is recovered from
\begin{equation}\label{eq:wgamma}
\xi(t,x)\, w(t,x,y) \;=\; - \int_{0}^{y} \partial_x\!\big(\,\xi(t,x)\,\widetilde v(t,x,y')\,\big)\,dy',
\qquad \widetilde v:= v - \overline v,\ \ \overline v(t,x):=\int_{0}^{1}\! v(t,x,\eta)\,d\eta.
\end{equation}
\begin{equation}
	\left\{
	\begin{aligned}
        \dt \xi +\partial_x (\xi \vbar)  &=0,  &&\text{ on }\T \times (0,T)\\
		\xi \left (\dt  \vbar +\vbar \cdot \partial_x \vbar \right )  -  {\nu}\partial_{xx} \vbar +  \partial_x \bigl (\xi^\gamma + \xi \int_0^1 \vtilde^2 \d y\bigr ) &=0,  &&\text{ on }\T \times (0,T)  \\
	\end{aligned}
	\right. 
	\label{eq: averaged CPE}
\end{equation}
as well as the equality
\begin{equation}\label{eq:vtilde}
    \begin{aligned}
        \xi \bigl ( \partial_{t}\vtilde + \vtilde \cdot \partial_x \vtilde + \vbar \cdot \partial_x \vtilde + \vtilde \cdot \partial_x \vbar +  w \cdot \partial_{y}\vtilde \bigr ) -  {\mu}\Delta \vtilde  {-\mu' \partial_{xx}\vtilde} - \partial_x \bigl( \xi \int_0^1 \vtilde^2 \d y \bigr )= 0, \ \text{ in }\ \Omega \times (0,T),
    \end{aligned}
\end{equation}
Note that equation \eqref{eq: averaged CPE} is a variant of the  compressible one-dimensional Navier-Stokes equation with the additional term $\xi \int_0^1 \vtilde^2 \d y$. The latter is  non-negative
provided $\xi$ is non-negative. This observation will be of crucial importance in the sequel. With this in mind, we establish uniform bounds for the density. For a
similar proof concerning the one-dimensional compressible Navier-Stokes equations, see, e.\ g., \cite{SH:98}.

\begin{lem}[$\xi \in \rL^\infty_t \rL^\infty_x$]\label{lem: infty density}\mbox{} \\
There are constants $C_1$, $C_2>0$, independent of $t$, such that
\begin{equation*}
    C_1 \leq \xi(t,x) \leq C_2 \ \text{ for all } \ (t,x) \in [0,T] \times \T.
\end{equation*}
\end{lem}

\begin{proof}
    We start by noticing that the momentum equation of \eqref{eq: averaged CPE} can be rewritten equivalently as
    \begin{equation*}
        \dt ( \xi \vbar) + \partial_x ( \xi \vbar^2) - \nu \partial_{xx}\vbar + \partial_x \bigl ( \xi^\gamma + \xi \int_0^1 \vtilde^2 {\,\d y}\bigr ) = 0 \ \text{ on }\ \T \times (0,T).
    \end{equation*}
    In particular, it follows that
    \begin{equation*}
        \dt ( \xi \vbar) = \partial_x P, \ \text{ where } \ P = \nu \partial_x \vbar  - \xi\vbar^2 - \xi^\gamma - \xi \int_0^1 \vtilde^2 \d y.  
    \end{equation*}
    Defining the function $\alpha$ by 
    \begin{equation*}
\alpha(t,x):=\int_0^tP(s,x)\,\d s+\int_0^x\xi_0(z)\vbar_0(z)\,\d z,
    \end{equation*}
It follows that
    \begin{equation*}
        \dt \alpha = P, \enspace \partial_x \alpha = \xi \vbar \ \text{ and } \ \alpha(t=0) = \int_0^x \xi_0 \vbar_0.
    \end{equation*}
    Moreover, it follows from H\"older's inequality, the conservation of mass and \autoref{lem: energy} that
    \begin{equation*}
        \| \partial_x \alpha \|_{\rL^\infty_t \rL^1_x} \leq C \sup_{t \in [0,T]}  \int_0^1 | \xi \cdot \vbar | \leq C \| \xi \|_{\rL^\infty_t \rL^1_x} ^{ {\frac{1}{2}}}\| \sqrt{\xi} \vbar \|_{\rL^\infty_t \rL^2_x} \leq C.
    \end{equation*}
    By similar arguments we further find
\begin{equation*}
 \|\alpha\|_{\rL^\infty_t\rL^1_x}
 \leq C_T\big(\|\partial_x\vbar\|_{\rL^1_t\rL^1_x}
 +\|\sqrt{\xi}v\|_{\rL^\infty_t\rL^2}^2
 +\|\xi^\gamma\|_{\rL^\infty_t\rL^1_x}
 +\|\xi_0\|_2\|\vbar_0\|_2\big)\leq C.
\end{equation*}
In particular, the one-dimensional embedding $\rH^{1,1}_x \hookrightarrow \rL^\infty_x$ implies that $\alpha \in \rL^\infty_t \rL^\infty_x$. For any smooth function $F$, we compute
    \begin{equation*}
        \begin{aligned}
            \dt (\xi F(\alpha)) + \vbar\cdot  \partial_x (\xi F(\alpha)) &= \dt \xi \cdot F(\alpha) + \xi F'(\alpha) \dt \alpha + \vbar \cdot \bigl ( \partial_x \xi  F(\alpha) + \xi F'(\alpha) \partial_x \alpha \bigr ) \\ 
            &= \xi \partial_x \vbar \bigl (\nu F'(\alpha) -F(\alpha) \bigr ) - \xi F'(\alpha)  \bigl (\xi^{\gamma} + 
        \xi
        \int_0^1 \vtilde^2 \d y \bigr ) .
        \end{aligned}
    \end{equation*}
  {Choosing $F(\alpha) = \mathrm{e}^{\frac{1}{\nu}\alpha}$ and recalling that the density remains strictly positive on every compact time interval contained in the maximal existence interval,
} we obtain
    \begin{equation*}
        \dt (\xi  \mathrm{e}^{\frac{1}{\nu}\alpha}) + \vbar\cdot  \partial_x (\xi  \mathrm{e}^{\frac{1}{\nu}\alpha})  \leq 0.
    \end{equation*}
    Owing to the maximum principle for the transport equation, and the fact that $\alpha$ is uniformly bounded as well as $\xi_0, \alpha_0 \in \rL^\infty$, we conclude that
    \begin{equation*}
        \| \xi  \mathrm{e}^{\frac{1}{\nu}\alpha} \|_{\rL^\infty_t \rL^\infty_x} \leq C \| \xi_0 \|_{\infty} \cdot \mathrm{e}^{\frac{1}{\nu}\| \alpha_0 \|_{\infty}} \leq C.
    \end{equation*}
    The desired upper bound then follows from 
    \begin{equation*}
        \| \xi \|_{\rL^\infty_t \rL^\infty_x} = \| \xi \mathrm{e}^{\frac{1}{\nu}(\alpha-\alpha)} \|_{\rL^\infty_t \rL^\infty_x} \leq C\|  \mathrm{e}^{-\frac{1}{\nu}\alpha} \|_{\rL^\infty_t \rL^\infty_x} \cdot \|  \xi \mathrm{e}^{\frac{1}{\nu}\alpha} \|_{\rL^\infty_t \rL^\infty_x} \leq C,
    \end{equation*}
    where we used the Banach algebra structure of $\rL^\infty$ and the uniform boundedness of $\alpha$. Concerning the lower bound of the density, we argue analogously and calculate
    \begin{equation*}
         \dt \Bigl(\frac{1}{\xi} F(\alpha)\Bigr) + \vbar\cdot  \partial_x \Bigl(\frac{1}{\xi} F(\alpha)\Bigr) = \frac{1}{\xi} \partial_x \vbar \bigl ( \nu F'(\alpha) + F(\alpha) \bigr )- F'(\alpha) \bigl ( \xi^{\gamma-1} + \int_0^1 \vtilde^2 \d y \bigr ).
    \end{equation*}
    Choosing $F(\alpha) = \mathrm{e}^{-\frac{1}{\nu}\alpha}$ we conclude that 
    \begin{equation*}
        \dt \Bigl(\frac{1}{\xi}  \mathrm{e}^{-\frac{1}{\nu}\alpha}\Bigr) + \vbar\cdot  \partial_x \Bigl(\frac{1}{\xi}  \mathrm{e}^{-\frac{1}{\nu}\alpha}\Bigr) = \frac{1}{\nu} \mathrm{e}^{-\frac{1}{\nu}\alpha} \Bigl(\xi^{\gamma-1}+ \int_0^1 \vtilde^2 \d y \Bigr).
    \end{equation*}
    Introducing hydrostatic Lagrangian variables, we obtain
    \begin{equation*}
        \dt  \Bigl(\frac{1}{\zeta}  \mathrm{e}^{-\frac{1}{\nu}A}\Bigr) =  \frac{1}{\nu} \mathrm{e}^{-\frac{1}{\nu}A} \Bigl(\zeta^{\gamma-1}+ \int_0^1 \tilde{V}^2 \d y \Bigr),
    \end{equation*}
where $\zeta$ and $V$ are defined as in \autoref{sec: lagrange} and we have set $A(t,x_\rH):= \alpha(t,\rX(t,x_\rH))$. Integrating in time and applying the spatial $\rL^\infty$-norm, we obtain
    \begin{equation*}
        \| \frac{1}{\xi}(t) \mathrm{e}^{-\frac{1}{\nu}\alpha(t)} \Bigr\|_{\infty} \leq C \Bigl ( \|\tfrac{1}{\xi_0} \mathrm{e}^{-\frac{1}{\nu}\alpha_0}\|_\infty + \int_0^t \| \xi^{\gamma-1}(s) \bigr\|_{\infty} \,\d s + \int_0^t \| \int_0^1 \vtilde^2 \d y \|_{\infty} \d s \Bigr).
    \end{equation*}
    Using the previously obtained upper bound on $\xi$ we control $\|\xi^{\gamma-1}\|_{\rL^\infty_t \rL^\infty_x}\le C$, and by \autoref{lem: energy} together with the two-dimensional embedding
    \begin{equation}\label{eq: useful embedding}
        \rH^1(\Omega) = \rH^1(\T;\rL^2(0,1)) \cap \rL^2(\T;\rH^1(0,1)) \hookrightarrow \rL^\infty(\T;\rL^2(0,1)),
    \end{equation}
we have
\begin{equation*}
 \int_0^t\|\int_0^1\vtilde^2\,\d y\|_\infty\,\d s
 \leq C\int_0^t\|\vtilde\|_{\rH^1(\Omega)}^2\,\d s
 \leq C\int_0^t\|\nabla v\|_2^2\,\d s\leq C.
\end{equation*}
Here the zero vertical mean of $\vtilde$ gives Poincar\'e's inequality,
so this step does not require a lower bound for $\xi$.
 Arguing as for the upper bound we find that $\| \frac{1}{\xi}\|_{\rL^\infty_t \rL^\infty_x}\leq C$ and we conclude the desired lower bound for the density.
\end{proof}
\noindent
\begin{rem}
    { 
For every fixed $\gamma\geq1$, the positive upper and lower density
bounds control all density powers appearing below, including
$\xi^{\gamma-3}$ when $\gamma<3$. The case $\gamma=1$ is treated
directly with the logarithmic internal energy and the same subsequent
estimates. Constants may depend on $\gamma$; no uniformity as
$\gamma\downarrow1$ is claimed.
}
\end{rem}

Having established lower  and upper bounds for the density, { there is no longer any need to distinguish} between $\sqrt{\xi}v$ and $v$. In fact, there are  constants $C_1$, $C_2>0$ such that
\begin{equation*}
   C_1\| v \|_2 \leq  \| \sqrt{\xi} v \|_2 \leq C_2 \| v \|_2.
\end{equation*}
We are now in a position to improve the regularity of the density. To do so, we introduce the quantity
\begin{equation*}
    G:= \nu \frac{\partial_x \xi}{\xi^2}+ \vbar,
\end{equation*}
which we will also denote as the \emph{hydrostatic flux}. This hydrostatic flux is essential to upgrade the uniform bounds established in \autoref{lem: infty density} to bounds of the derivative.
\begin{lem}[$\rL^\infty_t \rH^1_x$-bounds for $\xi$]\label{lem:nabla xi} \mbox{} \\ 
There is a continuous function $B_1$ on $[0,T]$, depending on the data $\| \xi_0 \|_{\rH^1}$, $\| v_0 \|_{\rH^1}$ and $t$, such that 
\begin{equation*}
 \sup_{0\leq s\leq t}\|\partial_x\xi(s)\|_2^2
 +\int_0^t\left(
 \nu\gamma\|\xi^{\frac{\gamma-3}{2}}\partial_x\xi\|_2^2
 +\nu\big\|\|\vtilde\|_{\rL^2_y}\frac{\partial_x\xi}{\xi}\big\|_{\rL^2_x}^2
 \right)\,\d s\leq B_1(t),\quad 0\leq t\leq T.
\end{equation*}

\end{lem}

\begin{proof}
    The continuity equation as well as \autoref{lem: infty density} yield 
    \begin{equation*}\label{eq: vbar two order}
        -\vbar_{xx}= \partial_x\left (\frac{\dt\xi}{\xi}+\frac{\partial_x\xi\,\vbar}{\xi} \right )
        =\dt \left ( \xi\frac{\partial_x\xi}{\xi^2} \right ) + \partial_x \left ( \xi\frac{\partial_x\xi\,\vbar}{\xi^2} \right ).
    \end{equation*}
    Inserting this expression into the momentum equation \eqref{eq: averaged CPE}$_2$ yields
    \begin{equation*}
        \dt \left ( \xi\Big(\nu\frac{\partial_x\xi}{\xi^2}+\vbar\Big) \right )
        +\partial_x \left (\xi\,\vbar \Big(\nu\frac{\partial_x\xi}{\xi^2}+\vbar\Big)\right )
        +\partial_x \left (\xi^\gamma+\xi\int_{0}^1 \vtilde^2\,\d y\right)=0.
    \end{equation*}
    Specifically, setting $G:=\nu\dfrac{\partial_x\xi}{\xi^2}+\vbar$ we obtain
    \begin{equation*}
        \dt \left ( \xi G \right )+\partial_x \left (\xi\,\vbar \cdot G\right )+\partial_x \left (\xi^\gamma+\xi\int_{0}^1 \vtilde^2\,\d y\right)=0.
    \end{equation*}
    Taking the inner product of the above equality with the hydrostatic flux $G$ yields 
    \begin{equation*}
    \begin{aligned}
         \frac{1}{2} \dt \| \sqrt{\xi}\, G \|^2_2 + \dt \|\mathrm{e}(\xi) \|_1 
         &\;+\; \gamma \nu\bigl\| \xi^{\frac{\gamma-3}{2}} \partial_x \xi \bigr\|^2_2
         \;+\nu\; \bigl \|  \| \vtilde \|_{\rL^2_y} \cdot\tfrac{\partial_x \xi }{\xi} \bigr \|^2_{\rL^2_x} \\
         &= -2 \int_\T \xi \left (\int_0^1 \partial_x \vtilde \cdot \vtilde \,\d y \right) G \,\d x 
            \;-\; \int_\T \partial_x \xi \left (\int_0^1 \vtilde^2 \,\d y \right) \vbar \,\d x ,
    \end{aligned}     
    \end{equation*}
where $\mathrm{e}$ is defined in \autoref{lem: energy}.
 By H\"older's, Young's and Jensen's inequalities as well as \autoref{lem: infty density}, we obtain
    \begin{equation*}
    \begin{aligned}
        \Bigl| \int_\T \xi \Bigl(\int_0^1 \partial_x \vtilde \cdot \vtilde \,\d y \Bigr) G \,\d x \Bigr|
        &\leq C \Bigl\| \int_0^1  \partial_x \vtilde \cdot \vtilde \,\d y \Bigr \|_{ \rL^2_x} \, \| \sqrt{\xi}\, G \|_2 \\
        &{\leq C
        \big\|\|\partial_x\vtilde\|_{\rL^2_y}
                   \|\vtilde\|_{\rL^2_y}\big\|_{\rL^2_x}
        \|\sqrt{\xi}G\|_2}\\
        &{\leq C\|\partial_x\vtilde\|_2
           \|\vtilde\|_{\rL^\infty_x\rL^2_y}\|\sqrt{\xi}G\|_2}\\
        &\leq C \| v \|^2_{\rH^1} \, \| \sqrt{\xi}\, G \|_2^2 + C\| v \|^2_{\rH^1},
    \end{aligned}
    \end{equation*}
    where in the last step we used the embedding \eqref{eq: useful embedding}. For the second addend, H\"older's and Young's inequalities and \autoref{lem: infty density} give
    \begin{equation*}
    \begin{aligned}
        \Bigl| \int_\T \partial_x \xi \Bigl(\int_0^1 \vtilde^2 \,\d y \Bigr) \vbar \,\d x \Bigr|
        &{\leq C\int_\T
 \left|\frac{\partial_x\xi}{\xi}\right|\|\vtilde\|_{\rL^2_y}^2
 |\vbar|\,\d x} \\
        &\leq \eps \bigl\|\frac{\partial_x \xi}{\xi} \, \| \vtilde \|_{\rL^2_y}  \bigr\|^2_{\rL^2_x}
              + C \bigl\| \| \vtilde \|_{\rL^2_y} \, \vbar \bigr\|^2_{\rL^2_x} \\
        &\leq \eps \bigl\|\frac{\partial_x \xi}{\xi} \, \| \vtilde \|_{\rL^2_y} \bigr\|^2_{\rL^2_x}
              + C \|  v \|^2_{\rL^2} \, \| \vbar \|^2_{\rH^1} .
    \end{aligned}
    \end{equation*}
    Combining the above estimates, we see that
    \begin{equation*}
    \begin{aligned}
        \frac{1}{2} \dt \| \sqrt{\xi}\, G \|^2_2 + \dt \| \mathrm{e}(\xi) \|_1 
        +\nu \gamma \bigl\| \xi^{\frac{\gamma-3}{2}} \partial_x \xi \bigr\|^2_2  
        +  {\frac{\nu}{2}}\bigl \|  \| \vtilde \|_{\rL^2_y} \tfrac{\partial_x \xi }{\xi} \bigr \|^2_{\rL^2_x} 
        \;\leq\; C\bigl (  1+ \| v \|^2_2+\| \sqrt{\xi}\, G \|^2_2 \bigr ) \cdot \|v \|^2_{\rH^1} .
    \end{aligned}     
    \end{equation*}
    The claimed estimate follows from integrating in time, applying Gronwall's inequality, and using
    \begin{equation*}
        \| \partial_x \xi \|_2^2 \leq C \big\| \nu\sqrt{\xi} \,\frac{\partial_x \xi}{\xi^2} \big\|^2_2 
       {\le} C \bigl (\| \sqrt{\xi}\, G \|^2_2 + \| \sqrt{\xi}\, \vbar \|^2_2 \bigr ) 
        \leq C \| \sqrt{\xi}\, G\|^2_2 + C,
    \end{equation*}
    where we used \autoref{lem: energy} in the last step.
\end{proof}
\noindent

Controlling the spatial derivative of $\xi$ immediately gives rise to bounds of the temporal derivative of the density.

\begin{cor}[$\rH^1_t \rL^2_x$-bounds for $\xi$]\label{cortime} \mbox{} \\ 
There is a continuous function $B_2$ on $[0,T]$, depending on the data $\| \xi_0 \|_{\rH^1}$, $\| v_0 \|_{\rH^1}$, $B_1$ and $t$, such that 
\begin{equation*}
{ 
\int_0^t\|\dt\xi(s)\|_2^2\,\d s\leq B_2(t),\quad t\in[0,T].
}
\end{equation*}
\end{cor}

\begin{proof}
      Taking inner products of the equation of continuity with $\dt \xi$ yields in view of H\"older's inequality and \autoref{lem: infty density}
      \begin{equation*}
          \begin{aligned}
              \| \dt \xi \|^2_2 &\leq \bigl | \int_\T \xi \cdot \partial_x \vbar \cdot \dt \xi \bigr | + \bigl | \int_\T \partial_x \xi \cdot \vbar \cdot \dt \xi \bigr | \\ &\leq C \bigl ( 1 + \| \partial_x \xi \|^2_2 \bigr) \cdot \| v \|_{\rH^1}^2  + \eps \| \dt \xi \|^2_2.
          \end{aligned}
      \end{equation*}
      Integration in time and  {absorption of the time derivative} then imply the claimed estimate in view of the energy bounds \autoref{lem: energy} and the established bounds on the density \autoref{lem:nabla xi}.

{ 
\begin{equation*}
 \int_0^t\|\dt\xi\|_2^2\,\d s
 \leq C\left(1+\sup_{0\leq s\leq t}\|\partial_x\xi(s)\|_2^2\right)
       \int_0^t\|v\|_{\rH^1}^2\,\d s\leq B_2(t).
\end{equation*}
}
\end{proof}
\noindent
Next, we turn our attention to the nonlinear parabolic equation \eqref{eq:vtilde}. A crucial observation is that the regularity in the vertical direction can be improved independently of the horizontal direction. The reason for this is that the vertical velocity $w$ admits more regularity in the $y$-direction, which follows from the representation \eqref{eq:w}.
{ 
We write $\vtilde_y:=\partial_y\vtilde=\partial_yv$, with zero traces at $y=0,1$ by \eqref{eq:bc}.
}
\begin{lem}[$\rL^\infty_t \rL^2_x \cap \rL^2_t \rH^1_x$-bounds for $\vtilde_y$]\label{lem: vtilde}\mbox{} \\
There is a continuous function $B_3$ on $[0,T]$, depending on the data $\| \xi_0 \|_{\rH^1}$, $\| v_0 \|_{\rH^1}$ and $t$, such that 
\begin{equation*}
    \| \sqrt{\xi} \vtilde_y \|^2_2 + \int_0^t \nu \| \partial_{x} \vtilde_y \|^2_2 + \mu \| \partial_y \vtilde_y \|^2_2 \d s\leq B_3(t) \ \text{ for all } \ t\in [0,T].
\end{equation*}
\end{lem}
\begin{proof}
    Taking inner products of \eqref{eq:vtilde} with $-\partial_y \vtilde_y$ yields
    \begin{equation*}
        \frac{1}{2}\dt \int_\Omega \xi \vtilde_y^2 - \frac{1}{2} \int_\Omega \dt \xi \cdot \vtilde_y^2 - \int_\Omega  \xi \bigl (\vtilde \cdot \partial_x \vtilde + \vbar \cdot \partial_x \vtilde + \vtilde \cdot \partial_x  \vbar +  w\cdot \partial_{y}\vtilde \bigr ) \partial_y \vtilde_y + \nu \| \partial_{x} \vtilde_y \|^2_2 + \mu \| \partial_y \vtilde_y \|^2_2 =0.
    \end{equation*}
    Integrating by parts and using the representation \eqref{eq:w} yield
    \begin{equation*}
        \begin{aligned}
            -\int_\Omega \xi w \cdot \partial_y \vtilde \cdot \partial_y \vtilde_y = \frac{1}{2} \int_\Omega \xi \partial_y w \cdot \vtilde_y^2 = -\frac{1}{2} \int_\Omega \partial_x (\xi \vtilde) \cdot \vtilde_y^2 = \int_\Omega \xi  \vtilde \cdot \partial_x \vtilde_y \cdot \vtilde_y.  
        \end{aligned}
    \end{equation*}
    Moreover, we obtain
    \begin{equation*}
     \begin{aligned}
            -\int_\Omega \xi \vtilde \cdot \partial_x \vtilde \cdot \partial_y \vtilde_y &= \int_\Omega \xi \cdot \partial_x  \vtilde \cdot \vtilde_y^2 + \int_\Omega \xi \vtilde \cdot \partial_x \vtilde_y \cdot \vtilde_y, \enspace   -\int_\Omega \xi \vtilde \cdot \partial_x \vbar \cdot \partial_y \vtilde_y =\int_\Omega \xi \cdot \partial_x \vbar \cdot \vtilde_y^2 \  \text{  and }\\ 
             -\int_\Omega \xi \vbar \cdot \partial_x \vtilde \cdot \partial_y \vtilde_y &= \int_\Omega \xi \vbar \cdot \partial_x \vtilde_y \cdot \vtilde_y = - \frac{1}{2} \int_\Omega \partial_x ( \xi \vbar ) \cdot \vtilde_y^2.    
     \end{aligned}
    \end{equation*}
    Combining the above calculations and using the equation of continuity, we conclude
    \begin{equation*}
        \frac{1}{2}\dt \| \sqrt{\xi} \vtilde_y \|^2_2   + \nu \| \partial_{x} \vtilde_y \|^2_2 + \mu \| \partial_y \vtilde_y \|^2_2 = -2 \int_\Omega \xi   \vtilde  \cdot \partial_x \vtilde_y \cdot  \vtilde_y - \int_\Omega \xi \cdot \partial_x v \cdot \vtilde_y^2. 
    \end{equation*}
    In view of H\"older's and Young's inequality and \autoref{lem: infty density} we obtain
    \begin{equation*}
        \bigl | \int_\Omega \xi \cdot  \vtilde  \cdot \partial_x \vtilde_y \cdot  \vtilde_y \bigr | \leq C \|  \vtilde \cdot \vtilde_y \|^2_2 + \eps \| \partial_x \vtilde_y \|^2_2 \leq C \| \vtilde \|^2_4 \cdot \| \vtilde_y \|^2_4 + \eps  \| \partial_x \vtilde_y \|^2_2.
        \end{equation*}
    We estimate further using Ladyzhenskaya's inequality and the lower bound established in \autoref{lem: infty density} to obtain
    \begin{equation*}
          \| \vtilde \|^2_4 \cdot \| \vtilde_y \|^2_4  \leq C \| \vtilde \|_2 \cdot \| \vtilde \|_{\rH^1} \cdot \| \vtilde_y \|_2 \cdot  \| \vtilde_y \|_{\rH^1} \leq C \| \vtilde \|^2_2 \cdot  \| \vtilde \|^2_{\rH^1}  \cdot \| \sqrt{\xi}\vtilde_y \|^2_2 + \eps \| \nabla \vtilde_y \|^2_2.
    \end{equation*}
    Arguing in a similar way, we find
    \begin{equation*}
        \bigl |   \int_\Omega \xi \cdot \partial_x v \cdot \vtilde_y^2 \bigr | \leq C \| v \|_{\rH^1} \cdot \| \vtilde_y \|_2 \cdot \| \nabla \vtilde_y \|_2 \leq C \| v \|_{\rH^1}^2 \cdot \| \sqrt{\xi}\vtilde_y \|^2_2 + \eps \|\nabla \vtilde_y \|^2_2.
    \end{equation*}
    Absorbing the highest order norms, we conclude that
    \begin{equation*}
 \frac12\dt\|\sqrt{\xi}\vtilde_y\|_2^2
 +\frac{\nu}{2}\|\partial_x\vtilde_y\|_2^2
 +\frac{\mu}{2}\|\partial_y\vtilde_y\|_2^2
 \leq C\|v\|_{\rH^1}^2(1+\|v\|_2^2)\|\sqrt{\xi}\vtilde_y\|_2^2.
    \end{equation*}
    Integrating in time and applying Gronwall's inequality then yields the claimed estimate.
\end{proof}
\noindent
With the vertical estimates of the baroclinic mode in mind, we finally upgrade the estimates for the full velocity to obtain bounds in the solution space.
\begin{lem}[$\rH^1_t \rL^2_x \cap \rL^\infty_t \rH^1_x \cap \rL^2_t \rH^2_x$-bounds for $v$]\label{lem: est final} \mbox{} \\ 
There is a continuous function $B_4$ on $[0,T]$, depending on the data $\| \xi_0 \|_{\rH^1}$, $\| v_0 \|_{\rH^1}$, $B_1$, $B_3$ and $t$, such that 
\begin{equation*}
    \frac{1}{2} \mu \| \nabla v \|^2_2 + \frac{1}{2}\mu' \| \partial_xv \|^2_2  + \int_0^t\| \sqrt{ \xi}   (\dt v) \|^2_2  + \nu \| \partial_{xx} v \|^2_2  \d s
    \leq  {B_4(t)} \ \text{ for all} \ t \in [0,T].
\end{equation*}
\end{lem}
\begin{proof}
Taking inner products of \eqref{eq: CPE simplified}$_2$ with $\dt v$ yields in view of $\partial_y v = \partial_y \vtilde$  
\begin{equation*}
    \begin{aligned}
        \dt \frac{1}{2} \mu \| \nabla v \|^2_2 + \dt \frac{1}{2}\mu' \| \partial_xv \|^2_2 + \| \sqrt{\xi} (\dt v ) \|^2_2 &= - \int_\Omega \xi  v \cdot \partial_x v \cdot \dt v - \int_\Omega \xi w \cdot \partial_y \vtilde \cdot \dt v - \int_\Omega \partial_x (\xi^\gamma) \cdot \dt v \\ &\leq 
        C \bigl ( \| \xi v \cdot \partial_x v \|^2_2 + \| \xi w \cdot \partial_y \vtilde \|^2_2 + \| \xi^{\gamma-1}\partial_x \xi \|^2_2 \bigr ) + \eps \|\sqrt{\xi} (\dt v) \|^2_2.
    \end{aligned}
\end{equation*}
Moreover, the equation of momentum \eqref{eq: CPE simplified} yields after rearranging terms and using \autoref{lem: infty density} 
\begin{equation*}
    \begin{aligned}
        \nu \| \partial_{xx} v \|^2_2 &\leq C \bigl ( \| \sqrt{\xi} (\dt v ) \|^2_2 + \| \xi v \cdot \partial_x v \|^2_2 + \| \xi w \cdot \partial_y \vtilde \|^2_2 + \| \partial_y \vtilde_y \|^2_2 + \| \xi^{\gamma-1}\partial_x \xi\|^2_2 \bigr )  
    \end{aligned}
\end{equation*}
We conclude that there are constants $c,C>0$ such that
\begin{equation}
     \begin{aligned}\label{eq: estimates for v}
         &\dt \frac{1}{2} \mu \| \nabla v \|^2_2 + \dt \frac{1}{2}\mu' \| \partial_xv \|^2_2 +  {c}\| \sqrt{\xi} (\dt v ) \|^2_2 +  {c}\nu \| \partial_{xx} v \|^2_2 \\ &\leq C \bigl (  \| \xi v \cdot \partial_x v \|^2_2 + \| \xi w \cdot \partial_y \vtilde \|^2_2 + \| \partial_y \vtilde_y \|^2_2 + \| \partial_x \xi \|^2_2\bigr ) .
     \end{aligned}
\end{equation}
Note that the last two addends are already controlled by \autoref{lem: vtilde} and \autoref{lem:nabla xi} and therefore we proceed with the estimate of the first two nonlinear terms. Concerning the horizontal nonlinear term, we obtain in view of Ladyzhenskaya's inequality
\begin{equation*}
    \| \xi v \cdot \partial_x v \|^2_2 \leq C \| v \|_4^2 \cdot \| \partial_x v \|^2_4 \leq C \| v \|_2 \cdot \| v \|_{\rH^1} \cdot \| \nabla v \|_2 \cdot \| \partial_x v\|_{\rH^1}.
\end{equation*}
Note that $\| \partial_x v\|_{\rH^1} \leq C ( \| \nabla v \|_2 + \| \partial_{xx} v \|_2 + \| \partial_{x} \vtilde_y \|_2)$ and therefore 
\begin{equation*}
     \| \xi v \cdot \partial_x v \|^2_2 \leq C \| v \|^2_2 \cdot \| v \|_{\rH^1}^2 \cdot \| \nabla v \|^2_2 + \eps \bigl ( \| \nabla v \|^2_2 + \| \partial_{xx} v \|^2_2 + \| \partial_{x} \vtilde_y \|^2_2  {\bigr )}.
\end{equation*}
Finally, we estimate the vertical nonlinear term anisotropically in the vertical and horizontal direction, use an interpolation inequality and Poincar\'e's inequality for $\vtilde_y$ to obtain
\begin{equation}\label{xiw}
    \| \xi w \cdot \partial_y \vtilde \|^2_{\rL^2_x \rL^2_y} \leq C \| \xi w \|^2_{\rL^2_x \rL^\infty_y} \cdot \| \partial_y \vtilde \|^2_{\rL^\infty_x \rL^2_y} \leq C \| \xi \partial_y w \|^2_2 \cdot \| \partial_y \vtilde \|_2 \cdot \| \nabla \vtilde_y \|_{2} \leq C \| \partial_x ( \xi \vtilde ) \|^2_2 \cdot \| \partial_y \vtilde \|_2 \cdot \| \nabla \vtilde_y \|_{2},
\end{equation}
where we used the embedding $\rH^1_y \hookrightarrow \rL^\infty_y$ and the representation \eqref{eq:w}.
{ 
More explicitly, since $\xi$ is independent of $y$ and
$w|_{y=0,1}=0$, we have
\begin{equation*}
 \|\xi w\|_{\rL^2_x\rL^\infty_y}
 \leq C\|\xi w\|_{\rL^2_x\rH^1_y}
 \leq C\|\partial_y(\xi w)\|_2
 =C\|\xi\partial_yw\|_2
 =C\|\partial_x(\xi\vtilde)\|_2.
\end{equation*}
The first inequality follows from the one-dimensional Sobolev
embedding, the second from Poincar\'e's inequality, and the
last equality from \eqref{eq:w}.
}
Estimating further, we obtain in view of H\"older's inequality, \autoref{lem: infty density} and the embedding $\rH^1(\Omega) \hookrightarrow \rL^\infty_x \rL^2_y$ that
\begin{equation}\label{dx}
    \| \partial_x ( \xi \vtilde ) \|^2_2 \leq C \bigl ( \| \partial_x \xi \cdot \vtilde \|^2_2 + \|\xi \cdot  \partial_x \vtilde \|^2_2 \bigr ) \leq C \bigl ( \| \partial_x \xi \|^2_2 \cdot \| \vtilde \|^2_{\rL^\infty_x \rL^2_y} + \| \partial_x \vtilde \|^2_2 \bigr ) \leq C \bigl ( \| \partial_x \xi \|^2_2 \cdot \| v \|^2_{\rH^1} + \| \nabla v \|^2_{2} \bigr ).
\end{equation}
 {Combining \eqref{xiw} with \eqref{dx}}, using Young's inequality and $\| v \|_{\rH^1} \leq C ( \| v \|_2 + \| \nabla v \|_2)$, we conclude
\begin{equation*}
    \begin{aligned}
        \| \xi w \cdot \partial_y \vtilde \|^2_2
        &\leq C \bigl ( \| \partial_x \xi \|^2_2 \cdot \| v \|^2_{\rH^1} + \| \nabla v \|^2_{2} \bigr ) \cdot \| \partial_y \vtilde \|_2 \cdot \| \nabla \vtilde_y \|_{2} \\
        &\leq C \bigl ( \| \partial_x \xi \|^2_2 \cdot (\| v \|^2_{2}+ \| \nabla v \|^2_2 )\bigr ) \| \nabla v \|_2 \cdot \| \nabla \vtilde_y \|_2
        +C\| \nabla v \|^2_2 \cdot \| \nabla v \|^2_2
        +C\| \nabla \vtilde_y \|^2_2 \cdot \| \nabla v \|^2_2 \\
        &\leq C \bigl ( \| \partial_x \xi \|^4_2 \cdot (\| v \|^4_{2}+ \| \nabla v \|^2_2 \cdot \| \nabla v \|^2_2 ) \bigr )
        +C\| \nabla v \|^2_2 \cdot \| \nabla v \|^2_2
        +C\| \nabla \vtilde_y \|^2_2 \cdot \| \nabla v \|^2_2,
    \end{aligned}
\end{equation*}
{ 
where, in the second inequality, we used Young's inequality in the form
\begin{equation*}
 \|\nabla v\|_2^2\|\nabla v\|_2\|\nabla\vtilde_y\|_2
 \leq \frac12\|\nabla v\|_2^4
 +\frac12\|\nabla v\|_2^2\|\nabla\vtilde_y\|_2^2.
\end{equation*}
}
{ 
With the above estimates,
Gronwall's inequality and then time integration of
\eqref{eq: estimates for v} prove the claimed estimate.
The already controlled derivatives $\partial_x\vtilde_y$ and
$\partial_y\vtilde_y$ complete the $\rL^2_t\rH^2$-bound.
}
\end{proof}

\noindent
We are now in a position to provide the proof of \autoref{thm:globalwellposed}, which is a direct consequence of the a-priori estimates established above.
\begin{proof}[Proof of \autoref{thm:globalwellposed}]
{ 
Fix $T>0$ and first let $p=q=2$. Suppose that the maximal solution
provided by \autoref{lem: local} has $a_{\mathrm{max}}<T$.
By \autoref{lem: infty density}, \autoref{lem:nabla xi},
\autoref{cortime} and \autoref{lem: est final},
\begin{equation*}
 \sup_{0<t<a_{\mathrm{max}}}
 \left(\|\xi\|_{\rL^\infty_t\rH^1_x\cap\rH^1_t\rL^2_x}
       +\|v\|_{\E^v_{1,t}}\right)\leq C.
\end{equation*}
In particular, the norms in the continuation criterion of
\autoref{lem: local} remain bounded, a contradiction. Thus the Hilbert
solution exists up to every prescribed finite time $T$. 
}

 {Now let $p,q\in[2,\infty)$. By \autoref{lem: local} there exists a unique local maximal solution within the $(p,q)$-framework.
Since $\rH^{1,q}(\T)\hookrightarrow\rH^1(\T)$ and
$\rB_{qp}^{2(1-\nicefrac{1}{p})}(\Omega)\hookrightarrow\rH^1(\Omega)$,
the corresponding $p=q=2$ solution $(\xi,v)$ is global and, by uniqueness,
coincides with the maximal $(p,q)$-solution on its interval of existence.
For $p=2$ the initial embedding follows from
$\rB_{q2}^1\hookrightarrow\rH^{1,q}\hookrightarrow\rH^1$;
for $p>2$ it follows from the excess smoothness.
All subsequent estimates are first applied on
$0<t<\min\{T,a_{\mathrm{max}}\}$, where the $(p,q)$-norms are finite,
with constants independent of $t$. We now verify that this solution satisfies 
\begin{equation*}
    \xi \in \rL^\infty(0,T; \rH^{1,q}(\T)) \ \text{ and } \ v\in \rLp(0,T;\rH^{2,q}(\Omega)) \cap \rH^{1,p}(0,T;\rLq(\Omega)).
\end{equation*}
{ Then the blow-up criterion in \autoref{lem: local} shows that $(\xi,v)$ is global in the $(p,q)$-setting.}
We first record that by \autoref{lem:nabla xi} and  \autoref{lem: est final}
\begin{equation*}
    \| \xi \|_{\rL^\infty_t \rH_x^1} + \|v \|_{\rL^2_t \rH^2_x } + \| v\|_{\rL^\infty_t \rH^1_x} + \| v \|_{\rH^1_t \rL^2_x} \leq C_T.
\end{equation*}
Testing the equation for $G$ in the proof of \autoref{lem:nabla xi}
with $|G|^{q-2}G$, using
$\partial_x\xi=\xi^2(G-\vbar)/\nu$ and the density bounds,
estimating the remaining $\vbar$-source by the Hilbert bounds,
and discarding the nonnegative damping term gives
\begin{equation*}
 \|\xi^{1/q}G\|_{\rL^\infty_t\rL^q}
 \leq C_T\left(
 1+\|G(0)\|_q+
 \int_0^t\|v(s)\|_{\rH^1}\|v(s)\|_{\rH^2}\,\d s
 \right)
 \leq C_T,
\end{equation*}
where we used
$\|\partial_x\int_0^1\vtilde^2\,\d y\|_q
\leq C\|v\|_{\rH^1}\|v\|_{\rH^2}$.
The definition of $G$ and uniform positivity of $\xi$ therefore yield
\begin{equation*}
 \|\partial_x\xi\|_{\rL^\infty_t\rL^q}
 +\|\xi\|_{\rL^\infty_t\rH^{1,q}}\leq C_T.
\end{equation*}
As in \autoref{cortime}, the continuity equation gives
$\|\dt\xi\|_{\rL^2(0,t;\rL^q)}\leq C_T$. It remains to show the $(p,q)$-regularity for the velocity.
Dividing \eqref{eq: CPE simplified}$_2$ by $\xi$ and freezing the
principal coefficients at $\xi_0$, we obtain
\begin{equation*}
 \begin{aligned}
 \dt v-\frac{\nu}{\xi_0}\partial_{xx}v
       -\frac{\mu}{\xi_0}\partial_{yy}v
 =-v\partial_xv-w\partial_yv
   -\gamma\xi^{\gamma-2}\partial_x\xi+\left(\frac1{\xi}-\frac1{\xi_0}\right)
          \left(\nu\partial_{xx}v+\mu\partial_{yy}v\right).
 \end{aligned}
\end{equation*}
Subdivide $[0,T]$ into
$0=s_0<s_1<\dots<s_n=T$ and set $I_j=(s_j,s_{j+1})$.
For each $t<a_{\mathrm{max}}$, only the intervals intersecting $(0,t)$
are used, and the last interval is truncated at $t$ if necessary.
Together with the uniform $\rH^{1,q}$-bound and positivity,
this implies
\begin{equation*}
 \|\frac1{\xi(\tau)}-\frac1{\xi(s_j)}\|_\infty
 \leq C_T|\tau-s_j|^{\frac{q-1}{2q}},
 \qquad \tau\in I_j.
\end{equation*}
We choose the size of the partition sufficiently small below and on $I_j$, we use the identity
\begin{equation*}
 \frac1{\xi}-\frac1{\xi_0}
 =
 \left(\frac1{\xi}-\frac1{\xi(s_j)}\right)
 +
 \left(\frac1{\xi(s_j)}-\frac1{\xi_0}\right).
\end{equation*}
Moving the contribution of the second term into the principal
part changes the frozen coefficient from $\xi_0^{-1}$ to
$\xi(s_j)^{-1}$. Thus, on $I_j$, we have
\begin{equation*}
 \begin{aligned}
 \dt v-\frac{\nu}{\xi(s_j)}\partial_{xx}v
       -\frac{\mu}{\xi(s_j)}\partial_{yy}v
 =-v\partial_xv-w\partial_yv
   -\gamma\xi^{\gamma-2}\partial_x\xi +\left(\frac1{\xi}-\frac1{\xi(s_j)}\right)
       \left(\nu\partial_{xx}v+\mu\partial_{yy}v\right).
 \end{aligned}
\end{equation*}
The remaining coefficient difference satisfies
\begin{equation*}
 \begin{aligned}
 \|
 \left(\frac1{\xi}-\frac1{\xi(s_j)}\right)
 \left(\nu\partial_{xx}v+\mu\partial_{yy}v\right)
 \|_{\rL^p(I_j;\rL^q)}
 \leq
 C_T(s_{j+1}-s_j)^{\frac{q-1}{2q}}
 \|v\|_{\rL^p(I_j;\rH^{2,q})}.
 \end{aligned}
\end{equation*}
The frozen coefficients are uniformly positive and bounded in
$\rH^{1,q}(\T)$, hence form a relatively compact family in
$\rL^\infty(\T)$. Fixed-coefficient maximal regularity, a finite covering
and small principal-coefficient perturbations therefore give uniform
constants. Every frozen operator has the same homogeneous Neumann
domain, so the boundary conditions and the initial trace compatibility
are preserved.
Choosing the mesh sufficiently small, the last term is therefore
absorbed in the estimate of \autoref{prop: lin system}, yielding
\begin{equation*}
 \begin{aligned}
 \|v\|_{\rH^{1,p}(I_j;\rL^q)\cap\rL^p(I_j;\rH^{2,q})}
 \leq C\big(
 \|v(s_j)\|_{\rB_{qp}^{2(1-\nicefrac{1}{p})}}
 +\|v\partial_xv+w\partial_yv
       +\gamma\xi^{\gamma-2}\partial_x\xi\|_{\rL^p(I_j;\rL^q)}
 \big).
 \end{aligned}
\end{equation*}
The time trace embedding controls
$v(s_{j+1})$ in $\rB_{qp}^{2(1-\nicefrac{1}{p})}(\Omega)$,
providing the initial value for the next interval.
Iterating over the finitely many subintervals of $(0,t)$ gives
\begin{equation*}
 \|v\|_{\E^v_{1,t}}
 \leq C_T\big(
 \|v_0\|_{\rB_{qp}^{2(1-\nicefrac{1}{p})}}
 +\|v\partial_xv\|_{\rL^p(0,t;\rL^q)}
 +\|w\partial_yv\|_{\rL^p(0,t;\rL^q)}
 +\|\gamma\xi^{\gamma-2}\partial_x\xi\|_{\rL^p(0,t;\rL^q)}
 \big).
\end{equation*}
The pressure term is bounded by the density estimates.
For the horizontal convection, it holds that
\begin{equation*}
 \|v\partial_xv\|_q
 \leq\|v\|_{2q}\|\partial_xv\|_{2q}
 \leq C_T(1+\|v\|_{\rH^{2,q}}^{1/2}).
\end{equation*}
Using the representation \eqref{eq:w}, we decompose
\begin{equation*}
 w\partial_yv
 =
 -\left(\int_0^y\partial_x\vtilde\,\d y'\right)\partial_yv
 -\frac{\partial_x\xi}{\xi}
  \left(\int_0^y\vtilde\,\d y'\right)\partial_yv.
\end{equation*}
For the first contribution, one has by $\rH^1(\T) \hookrightarrow \rL^\infty(\T)$ and interpolation that
\begin{equation*}
 \begin{aligned}
 \|\int_0^y\partial_x\vtilde\,\d y'\|_\infty
 &\leq C\|\partial_xv\|_2^{1/2}
       \left(\|\partial_xv\|_2+\|\partial_{xx}v\|_2\right)^{1/2}
 \leq C_T(1+\|v\|_{\rH^{2,q}}^{1/2}),\\
 \|\partial_yv\|_q
 &\leq C\|\partial_yv\|_2^{\frac{q}{2q-2}}
          \|\partial_yv\|_{\rH^{1,q}}^{\frac{q-2}{2q-2}}
       +C\|\partial_yv\|_2
 \leq C_T\big(1+\|v\|_{\rH^{2,q}}^{\frac{q-2}{2q-2}}\big).
 \end{aligned}
\end{equation*}
Consequently,
\begin{equation*}
 \|
 \left(\int_0^y\partial_x\vtilde\,\d y'\right)\partial_yv
 \|_q
 \leq C_T\big(1+
       \|v\|_{\rH^{2,q}}^{\frac{2q-3}{2q-2}}\big).
\end{equation*}
For the remaining contribution, we use
$\|\int_0^y\vtilde\,\d y'\|_\infty
\leq C\|v\|_{\rH^1}\leq C_T$ and anisotropic interpolation to obtain
\begin{equation*}
 \begin{aligned}
 \|
 \frac{\partial_x\xi}{\xi}
 \left(\int_0^y\vtilde\,\d y'\right)\partial_yv
 \|_q
 \leq C_T\|\partial_yv\|_{\rL^\infty_x\rL^q_y}
 \leq C_T\big(
 \|v\|_q^{\frac{q-1}{2q}}
 \|v\|_{\rH^{2,q}}^{\frac{q+1}{2q}}+\|v\|_q\big)
 \leq C_T\big(1+
       \|v\|_{\rH^{2,q}}^{\frac{q+1}{2q}}\big).
 \end{aligned}
\end{equation*}
Taking the $\rL^p$-norm in time and applying H\"older's and
Young's inequalities now yields
\begin{equation*}
 \begin{aligned}
 \|v\|_{\E^v_{1,t}}
 \leq C_T\big(
 1+\|v\|_{\rL^p_t\rH^{2,q}}^{1/2}
  +\|v\|_{\rL^p_t\rH^{2,q}}^{\frac{2q-3}{2q-2}}
  +\|v\|_{\rL^p_t\rH^{2,q}}^{\frac{q+1}{2q}}
 \big)
\leq\frac12\|v\|_{\E^v_{1,t}}+C_T,
 \end{aligned}
\end{equation*}
since all three exponents are strictly smaller than one for every finite
$q\geq2$ (the zero exponent at $q=2$ in the preceding interpolation
is simply the known $\rL^2$-bound). Absorption gives
$\|v\|_{\E^v_{1,t}}\leq C_T$, and the continuity equation yields
\begin{equation*}
 \|\dt\xi\|_{\rL^p(0,t;\rL^q)}
 \leq C_T\left(\|\partial_x\vbar\|_{\rL^p(0,t;\rL^q)}
             +\|\vbar\|_{\rL^p(0,t;\rL^\infty)}\right)
 \leq C_T\|v\|_{\rL^p(0,t;\rH^{2,q})}\leq C_T.
\end{equation*}
Together with the uniform $\rH^{1,q}$-bound for $\xi$,
\autoref{lem: local} excludes $a_{\mathrm{max}}<T$.
This proves the stated regularity and global well-posedness for
$p,q\in[2,\infty)$ under \autoref{asu: data}.
}
    
    \end{proof}

\end{document}